\documentclass[11pt]{article}

\usepackage{amsthm,amsfonts,amssymb,amsmath,color}
\usepackage{hyperref}

\numberwithin{equation}{section}

\renewcommand\d{\partial}
\renewcommand\a{\alpha}
\renewcommand\b{\beta}

\newcommand\s{\sigma}

\newcommand\R{\mathbb R}\newcommand\Z{\mathbb Z}

\def\g{\gamma}
\def\de{\delta}

\def\O{\Omega}
\def\th{\theta}
\def\k{\kappa}

\def\l{\lambda}

\def\epsilon{\varepsilon}
\def\e{\varepsilon}

\newcommand\br{\begin{rem}}
\newcommand\er{\end{rem}}
\newcommand\bp{\begin{pmatrix}}
\newcommand\ep{\end{pmatrix}}
\newcommand\be{\begin{equation}}
\newcommand\ee{\end{equation}}
\newcommand\ba{\begin{equation}\begin{aligned}}
\newcommand\ea{\end{aligned}\end{equation}}

\newcommand\nn{\nonumber}

\definecolor{darkgreen}{rgb}{0,0.5,0}
\definecolor{darkblue}{rgb}{0,0,0.7}
\definecolor{darkred}{rgb}{0.9,0.1,0.1}
\definecolor{lightblue}{rgb}{0,0.51,1}

\usepackage{layout}

\newcommand{\CalB}{\mathcal{B}}

\newcommand{\II}{{\mathbb I}}

\newcommand{\SSS}{{\mathbb S}}

\newcommand{\Id}{{\rm Id }}

\newcommand{\supp}{{\rm supp }}

\newcommand{\uu}{{\mathbf u}}
\newcommand{\vv}{{\mathbf v}}

\newcommand{\vr}{\varrho}

\newcommand{\vu}{\vc{u}}
\newcommand{\vf}{\vc{f}}

\newcommand{\vc}[1]{{\bf #1}}
\newcommand{\Div}{{\rm div}_x}
\newcommand{\Grad}{\nabla_x}

\newcommand{\dx}{{\rm d} {x}}

\newcommand{\intOe}[1]{\int_{\O_\e} #1 \ \dx}

\newcommand{\weakto}{\rightharpoonup}

\newcommand{\dive}{{\rm div\,}}

\newtheorem{defi}{Definition}[section]
\newtheorem{theorem}[defi]{Theorem}
\newtheorem{proposition}[defi]{Proposition}
\newtheorem{lemma}[defi]{Lemma}

\newtheorem{remark}[defi]{Remark}

\numberwithin{equation}{section}

\begin{document}

\title{Homogenization of the steady compressible Navier--Stokes equations in perforated domains with large holes for adiabatic exponent $2\leq \gamma<3$}

\author{Yong Lu \footnote{School of Mathematics, Nanjing University, Nanjing 210093, China. Email: {\tt luyong@nju.edu.cn}.} }

\date{}

\maketitle

\begin{abstract}

We study the homogenization of the three dimensional compressible Navier--Stokes equations with barotropic pressure $p(\varrho) = \varrho^{\gamma}$ in a bounded domain perforated by a large number of periodically distributed obstacles of size $O(\varepsilon^{\alpha})$, where $\varepsilon$ is the mutual distance between neighboring obstacles.  For the  `large holes' regime with $1\leq \alpha <3$, this problem has  remained open for decades since Masmoudi's pioneer work \cite{Mas-Hom} on the special case $\alpha = 1$ until recently the range $1<\alpha < \frac 32$ was covered  for adiabatic index $\gamma \geq 3$ in \cite{Lu2026}. In this paper we extend the result to  $2\leq \gamma <3$ and derive compressible Darcy's law in the homogenization limit for any $1 < \alpha < \frac 32 $. 

\end{abstract}


\medskip


\tableofcontents


\section{Introduction}

The derivation of macroscopic effective equations for viscous flow through a porous medium is a fundamental problem in homogenization.  In this paper we study the homogenization of  barotropic compressible Navier--Stokes equations in a bounded domain perforated by a large number of periodically distributed obstacles (holes). The distance between neighboring obstacles is measured by small parameter $\varepsilon$, while their size $a_{\e} = O(\e^{\a})$ with $\a\in (1, 3)$ which corresponds to the case of {\em large holes} or the {\em supercritical} case.

\subsection{Perforated domain}\label{sec:domain}
 Let $\O\subset \R^3$ be a bounded domain of class $C^2$, let $T$ be a simply connected closed domain of class $C^{2}$ such that
\be\label{def-T-C}
0\in T \subset Q_{0}:=\big(-\frac{1}{2}, \frac 12\big)^3, \quad Q_k := \big(-\frac 12,\frac 12\big)^3+k.
\ee
Let $0 < \e \ll 1$ be a small perforation parameter. Let $\{T_{\e,k}\}$ be a family of $C^2$ closed domains satisfying for any $k\in \Z^3$:
\be\label{def-holes1}
B(x_{\e,k},\de_1\, \e^\alpha)\subset  T_{\e,k}  \subset B(x_{\e,k},\de_2\, \e^\alpha)   \subset B(x_{\e,k},\de_3\, \e) \subset B(x_{\e,k},\de_4 \, \e)  \subset \e  Q_{k}
\ee
for some $x_{\e,k}\in T_{\e,k} $, some $\de_{2} > \de_{1} >0,  \ \de_{4} > \de_{3}>0$,  and $\a\geq 1$, all independent of $\e$.  The holes are  periodically distributed and are of the same shape: 
\be\label{def-holes3}
T_{\e,k} = x_{\e,k} + \e^\a T, \quad x_{\e,k} = \e x_0 + \e k,\quad \mbox{for some $x_0 \in T$,  for any $k\in \Z^3$.}
\ee
Without loss of generality, we may assume $x_0= 0$ throughout the paper.

We call the small domains $T_{\e,k}$ to be the \emph{holes} or \emph{obstacles}, the domain $\O$ to be the homogeneous domain without holes. The corresponding \emph{perforated domain} $\O_\e$ is defined as
\be\label{Omega-e}
\O_\e:=\O \setminus  \bigcup_{k\in K_\e}  T_{\e,k},\quad K_\e:=\{ k \in \Z^3 \ |\ \e  {Q}_k\subset \Omega\}.
\ee
The number of holes in $\Omega$ satisfies
\be\label{number-holes}
\# K_\e = \frac{|\O|}{\e^3}\big(1+o(1)\big),\quad \mbox{as $\e\to 0$}.\nn
\ee

\subsection{Previous results}

       We review some known results in the mathematical study of homogenization problems in fluid mechanics. The homogenization of the Stokes system in perforated domains has been systematically studied. Tartar \cite{Tartar1} considered the case $a_{\e} \sim \e$ and derived  Darcy's law.  Allaire \cite{All90-1, All90-2}  showed that the homogenized equations are determined by the ratio 
    \ba\nonumber
        \sigma_\varepsilon=\left(\frac{\varepsilon^d}{a_\varepsilon^{d-2}}\right)^\frac{1}{2},\quad d\geq3;
        \qquad
        \sigma_\varepsilon=\varepsilon\big | {\rm log}\frac{a_\varepsilon}{\varepsilon}\big | ^\frac{1}{2},\quad d=2.
    \ea
If $\lim_{\varepsilon\rightarrow 0}\sigma_\varepsilon=0$ corresponding to the case of {\em large holes}, the homogenized system is Darcy's law; if $\lim_{\varepsilon\rightarrow 0}\sigma_\varepsilon=\infty$ corresponding to the case of {\em small holes}, the homogenized equations remain the same as the original ones; if $\lim_{\varepsilon\rightarrow 0}\sigma_\varepsilon=\sigma_\ast\in (0,+\infty)$ corresponding to the case of {\em critical size of holes}, the homogenized equations satisfy Brinkman's law --- a combination of Darcy's law and the original Stokes equations.

Quantitative convergence rates for the homogenization of the Stokes system were shown in different settings.  See \cite{All90-1, All90-2} and further development in \cite{JLP25} for the dilute case ($a_{\e} \ll \e$). See also  \cite{Jing20, MR4172687}  for the  quantitative homogenization of Laplace system and  Lam\'e system.  For the non-dilute case $a_{\e} \sim \e$, the first quantitative result was given by Maru\v{s}i\'c-Paloka and  Mikeli\'c  \cite{MM96}, where $O(\e^{\frac 16})$ convergence rates were shown in dimension two ($d=2$).  This result was improved by Shen \cite{Shen22} and sharp $O(\sqrt \e)$ error was achieved for all $d \geq 2$.  Recently in \cite{BAO24}, Balazi \emph{et.\,al.}\,considered perforated domain with possibly connected solid structure, which is more physical relevant compared with isolated solid obstacles and sharp $O(\sqrt \e)$ convergence rate was obtained.

    Later, the homogenization study was extended to more complicated models describing fluid flows: Mikeli{\'c} \cite{Mikelic91} considered  the non-stationary incompressible Navier-Stokes equations; Masmoudi \cite{Mas-Hom} considered  the compressible Navier-Stokes equations; Feireisl, Novotn{\'y} and Takahashi \cite{FNT-Hom} considered  the Navier-Stokes-Fourier equations. In these studies, only the non-dilute case $a_{\e} \sim \e$ is considered and Darcy's law is recovered in the limit.  Recently in \cite{hofer-necasova-oschmann-2024}, H{\"o}fer, Ne{\v c}asov{\'a} and Oschmann proved quantitative homogenization toward Darcy’s law via a relative energy method for the compressible Navier–Stokes equations for the case $a_{\e}\sim \e$.

Cases with different sizes of holes are studied. In \cite{DFL17,FL15,LS18}, with collaborators the author considered the case of small holes for the compressible Navier-Stokes equations and it was shown that the homogenized equations remain the same as the original ones.  There are further developments in \cite{OP23, NO23, HKS21, BO22}.  
    
More general distribution of holes was also studied: Feireisl, Namlyeyeva and Ne{\v c}asov{\'a} \cite{FeNaNe} studied the incompressible Navier-Stokes equations with certain mild hypotheses concerning the shape of the holes and their mutual distance, and they derived the Brinkman's law; Bella and Oschmann \cite{BO23} considered the homogenization of compressible Navier-Stokes equations for the case of randomly perforated domains with small size of holes and they derived the same limiting equations.  Bella, Feireisl and Oschmann \cite{BFO23} considered the case of unsteady compressible Navier-Stokes equations at low Mach number under the assumption $\O_{\e}\to\O$ in the sense of Mosco's convergence and they derived the incompressible Navier-Stokes equations. 

There are also studies on the homogenization of non-Newtonian flows. See \cite{BM96,  LQ24} for the case  $a_{\e} \sim \e$ where Darcy's law was derived.  Very recently, the general supercritical case  $a_{\e}\sim \e^{\alpha}$ with $1<\alpha<\frac{3}{2}$ was covered in \cite{HLO26} and the subcritical case $\a >3$ was studied in \cite{LQZ26}; in particular, quantitative convergence rates were both given.

  However, for the classical compressible Navier-Stokes equations, the case $1<\a\leq 3$ has been open for decades since Masmoudi's result \cite{Mas-Hom} for the special case $\a = 1$ until very recently the author \cite{Lu2026} covered the range $1< \a < \frac 32$ for $\gamma \geq 3$. The assumption $\gamma  \geq 3$ ensures the uniform $L^{2}$ boundedness of   the pressure.  In this paper, we extend the result to $2\leq  \gamma <3$ and cover the range $1<\a < \frac 32$.

\subsection{Steady compressible Navier--Stokes equations}

We consider the following steady compressible Navier--Stokes equations in  $\O_\e$:
\be\label{NS1}
\dive (\vr \vu) = 0,
\ee
\be\label{NS2}
 \dive (\vr \vu \otimes \vu) +\nabla p(\vr) = \mu \dive \mathbb{S}(\nabla  \vu)   + \vr \vf,
\ee
\be\label{NS3}
\SSS (\nabla \vu) = \mu \left( \nabla \vu + \nabla^{\rm T} \vu - \frac{2}{3} (\dive \vu) \II \right) + \l (\dive \vu) \II,\ \mu > 0,\ \l \geq 0,
\ee
Here, $\vr$ is the fluid mass density, $\vu $ is the velocity field, $ p(\vr) $ is the barotropic pressure, $\SSS (\nabla \vu) $ is the Newtonian stress tensor,  $\mu>0, \ \l\geq 0$ are the viscosity coefficients. The fluid is driven by the external force $\vf$ satisfying $ \vf \in L^\infty(\R^3;\R^3).$

The density is nonnegative and the total mass of the fluid is fixed to be
\be\label{mass}
\int_{\Omega_\e} \vr \ \dx =M_{\e} > 0.
\ee
In addition, we impose the no-slip boundary condition
\be\label{boundary}
\vu=0\quad \mbox{on}\ \partial\Omega_\e.
\ee
We consider the barotropic pressure of the typical form
\be\label{pressure}
p(\vr)=  \vr^\gamma, \quad \gamma >1.
\ee


\subsection{Notations and weak solutions}
We use $L_0^q(\O)$ to denote the space of $L^q(\O)$ functions with zero mean value;  $W^{1,q}(\O)$ denotes classical Sobolev space, and $W^{1,q}_{0}(\O)$ denotes the completion of $C_c^\infty(\O)$ in $W^{1,q}(\O)$. 

Let $\tilde f$ denote the zero extension of any $f\in L^{1}(\O_{\e})$:
\ba 
\tilde f =  f    \ \mbox{in}  \ \O_{\e};  \quad \tilde f = 0 \   \mbox{in} \  \R^3 \setminus \O_{\e}.
\nn
\ea
While, we often omit the tilde and simply use $f$ as its zero extension.  We use $C$  to denote a generic positive constant independent of $\e$ whose values may differ from line to line; $(e_{i})_{i=1,2,3}$ stands for the standard Euclidean basis of $\R^{3}$. Throughout the paper, the limits as $\e \to 0$ are taken along a subsequence if necessary.

\medskip

We recall the definition of finite energy weak solutions:
\begin{defi}\label{def-weaksol}

A couple of functions $(\vr, \vu)$ is said to be a \emph{finite energy weak solution} of the compressible Navier-Stokes system \eqref{NS1}--\eqref{pressure} in $\O_\e$ provided:
\begin{itemize}

\item $\vr \geq 0~ \mbox{ a.e. in}~ \O_\e,$ and
\be\label{wk-est}
 \vu \in  W_0^{1,2}(\O_\e; \R^3),  \quad \vr \in  L^{\beta(\gamma)}(\O_\e) \ \mbox{for some} ~\beta(\gamma)  > \gamma, \quad   \int_{\O_\e}\vr \ \dx = M_{\e}.
\ee
\item For any test functions   $\psi \in C^\infty( \overline{\O}_\e)$   and $\varphi \in C_c^\infty( {\O_\e}; \R^3)$:
\be\label{wk-eq1}
\intOe{ \vr \vu \cdot \nabla \psi  }  =0,
\ee
\be\label{wk-eq2}
 \intOe{ \vr \vu \otimes \vu : \nabla \varphi+ p(\vr) \dive \varphi- \SSS(\nabla \vu) : \nabla \varphi + \vr \vf\cdot \varphi}=0.
\ee

 \item There holds the \emph{energy inequality}
\be\label{wk-energy}
\intOe{ \SSS(\nabla \vu):  \nabla \vu }\leq \intOe{ \vr\vf\cdot \vu }.
\ee

\item Moreover, a finite energy weak solution $(\vr, \vu)$ is said to be a \emph{renormalized weak solution} if
\be\label{renormal}
\int_{\R^3}{ b(\vr)\vu \cdot \Grad \psi + \Big( b( \vr) - b'(\vr) \vr \Big) \dive \vu\, \psi }\ \dx = 0
\ee
for any $\psi \in  C_c^\infty(\R^3)$, where $(\vr, \vu)$ were extended to be zero outside $\O_\e$,
and any $b\in C^0([0,\infty))\cap C^1((0,\infty))$ such that
\be\label{b-pt1}
b'(s)\leq C s^{-\lambda_0} \ \mbox{for}\  s\in (0,1],\quad \ b'(s)\leq C  s^{\lambda_1} \ \mbox{for}\  s\in [1,\infty),
\ee
with $\lambda_0<1, \ -1<\lambda_1 \leq \frac{\beta(\gamma)}{2}-1.$
\end{itemize}

\end{defi}

\begin{remark}\label{rem-exi}
For any fixed $\e>0$, the \emph{existence} of finite energy renormalized weak solutions defined above is known for $\g>\frac 32$, see \cite{LI4,  BREZNOV, FreSteWei, PloSokbook}. As shown in Theorem 4.3 in the monograph of Novotn\' y and Stra\v skraba \cite{N-book}, any finite energy weak solution $(\vr,\vu)$ satisfies
\begin{equation}\label{b-g}
\vr\in L^{\beta(\gamma)},\quad \beta(\gamma)= 3(\gamma-1) \ \ \mbox{if} \ \ 3/2<\gamma< 3,\quad \beta(\gamma)= 2\gamma \ \ \mbox{if} \ \ \gamma\geq 3.
\end{equation}
\end{remark}

\subsection{Main results}
Now we state our main result:
\begin{theorem}\label{thm}
Let $1<\a < \frac{3}{2}$, $2 \leq  \g < 3$ and assume $\sup_{\e>0} M_{\e} = M <\infty$. Let $(\vr_{\e}, \vu_{\e})$ be a renormalized finite energy weak solution to the compressible Navier-Stokes system \eqref{NS1}--\eqref{pressure} in $\O_\e$  in the sense of Definition \ref{def-weaksol}. Then as $\e \to 0$ the zero extension $(\tilde \vr_{\e},  \tilde \vu_{\e})$ has the limit
\ba\label{thm-1}
\tilde \vr_{\e} \to \vr \quad \mbox{strongly in} \ L^{3(\g-1)}(\Omega),  \quad \e^{\a -3}\tilde \vu_{\e} \to \vu \quad \mbox{weakly in} \ L^{2}(\Omega).
\ea
Moreover, $\vr^{\g} \in W^{1,2}(\Omega)$ and the limit couple $(\vr, \vu)$ satisfied the Darcy's law:
\ba\label{thm-2}
\dive(\vr \vu) = 0, \quad  \mu   M_{0}  \vr \vu =  \vr^2 \vf - \frac{\g}{\g+1} \nabla  \vr^{\g+1}, \  \mbox{in} \ \Omega.
\ea
and consequently 
\ba\label{thm-3}
 \mu   M_{0} \vu =   \vr \vf - \nabla  \vr^{\g},  \ \mbox{in $\{\vr>0\}$}.
\ea
Here $M_{0}$ is the permeability tensor which is a constant positive definite matrix. 

\end{theorem}

The rest of the paper is devoted to the proof of Theorem \ref{thm}.  Compared to the previous work \cite{Lu2026} for $\g \geq 3$, here we shall need a new construction of restriction operator and Bogovskii operator due to the low integrability of pressure.  The restriction operator introduced by Allaire \cite{All90-1} (see also \cite{Tartar1} for the special case $\a = 1$) plays a crucial role for the pressure extension. The Bogovskii type operator constructed in \cite{FL15} and \cite{DFL17} in perforated domains is crucial to derive uniform high integrability for the density. 

A restriction operator $R_{\e}$ is a linear operator from $W_0^{1,q}(\O;\R^3) $ to $ W_0^{1,q}(\O_\e;\R^3)$ satisfying certain compatibility conditions and uniform estimates. A perforated version of the Bogovskii operator $\CalB_{\e}$ in domain $\Omega_{\e}$ is usually defined by the composition of a restriction operator $R_{\e}$, a classical Bogovskii operator $\CalB_{\O}$ and the zero extension operator $E$: $\CalB_{\e} :  = R_{\e} \circ \CalB_{\O} \circ E$. The estimate of Bogovskii operator $\CalB_{\e}$ is determined by the estimate of restriction operator $R_{\e}$.  In the previous work \cite{Lu2026} with $\gamma \geq 3$, we could use
$$
\varphi_{\e} : = \CalB_{\e} (\vr^{\g} - \langle \vr^{\g} \rangle_{\O_{\e}}) 
$$
as a test function in the momentum equation to derive uniform $L^{2\g}$ integrability for the density, where the $W^{1,2}$ estimate of $\CalB_{\e}$ needs to be used, so we could employ the classical restriction operator by Allaire \cite{All90-1} in $W^{1,2}_{0}$ framework.  However, for smaller adiabatic number $2\leq \g <3$, in particular for the endpoint $\g = 2$, the classical theory only ensures $L^{3}$ integrability of density by employing the test function 
$$
\varphi_{\e} : = \CalB_{\e} (\vr - \langle \vr \rangle_{\O_{\e}}) 
$$
and we shall need $W^{1,3}_{0}$ estimate of $\CalB_{\e} $.  As shown in Section \ref{sec:ext-p}, we also need a restriction operator in $W^{1,3}_{0}$ framework to reach $\g = 2$ in order to define a proper extension of the pressure. 

Even though the classical restriction operator $R_{\e}$ is generalized by the author to $W^{1,q}_{0}$ framework under constrain $\frac{3}{2} < q < 3$ (see \cite{Lu-Stokes}), it does not cover the boarder line case $q = 3$. 

Different to the previous studies, in this paper, for the first time we give a new construction of restriction operator, which is slightly modified from the one introduced by Diening, Feireisl, and the author \cite{DFL17} which covers any $1< q < \infty$.  We shall also employ the Bogovskii type operator in $\Omega_{\e}$ constructed in \cite{DFL17}, which also covers any $1< q < \infty$, to derive uniform bounds for the density and velocity.  

\subsection{Poincar\'e's inequality, Korn's inequality  and Bogovskii  operator}\label{sec:Poi-Kor-Bog}

We introduce several tools  which will be frequently used throughout this paper. The first one is the Poincar\'e inequality in perforated domains (see  \cite[Lemma 3.4.1]{All90-2}):  
\begin{lemma}\label{lem-poincare} Let $\O_\e$ be given in \eqref{Omega-e}. Let $1\leq q <3$. For any  $u\in W_0^{1, q}(\O_\e)$ there holds
\be\label{poincare}
\|u\|_{L^q(\O_\e)}\leq C  \min\{1, \e^{\frac{3-(3-q)\a}{q}} \} \|\nabla u\|_{L^q(\O_\e)}.
\ee

\end{lemma}

We then give the following standard Korn type inequality:
\begin{lemma} \label{lem-Korn}
Let $\O_{\e}$ be defined in \eqref{Omega-e} and  let $1<q<\infty$. For arbitrary $ \uu \in W_0^{1,q}(\O_{\e};\mathbb{R}^3)$, there holds
\begin{equation}\label{Korn}
  \|\nabla  \uu \|_{L^q(\O_{\e})}  \leq C(q)\|\nabla \vu + \nabla^{\rm T} \vu\|_{L^q(\O_{\e})}.
\end{equation}

\end{lemma}

\medskip

We recall the classical Bogovskii operator (see \cite{BOG}, \cite{Galdi-book}):
    \begin{lemma}\label{lem-bogov}
        Let $\O$ be a bounded Lipschitz domain and $1<q < \infty$. Then there exists a linear operator
        \ba\nonumber
            \mathcal{B}_{\O}: L_0^q(\O) \to W_0^{1,q}(\O;\mathbb{R}^3)
        \ea
        such that for arbitrary $f\in L_0^q(\O)$ there holds  
        \ba\nonumber
        \operatorname{div}\mathcal{B}_{\O}(f)=f \ \text{a.e in }\Omega,  \quad     \| \mathcal{B}_{\O}(f)\|_{W_0^{1,q}(\O;\mathbb{R}^3)}\le C \|f\|_{L^q(\O)}.
        \ea
    \end{lemma}

\subsection{Local problem}

To show the homogenization process, we need special oscillating test functions that are introduced by Allaire \cite{All90-1, All90-2} by employing the following so-called {\em  local problem}: 
\be\label{pb-local}
\begin{cases}
-\Delta w^i + \nabla q^i =  0 & \text{in } \R^3 \setminus  T,\\
\dive w^i =0 & \text{in } \R^3 \setminus  T,\\
w^i =0 & \text{on } T,\\
w^i =   e^i, & \text{at infinity},
\end{cases}
\ee
Allaire \cite{All90-1} showed that the Dirichlet problem \eqref{pb-local} is well-posed in homogeneous Sobolev spaces $D^{1,2}(\R^{3}\setminus T;\R^{3}) \times L_0^{2}(\R^{3}\setminus T)$ and showed the decay estimates:
\ba\label{local-decay}
| \nabla^{j} w^{i} |_{L^{q}(\O)}  \leq C |x|^{-1-j}, \quad  | \nabla^{j} q^{i} | \leq C |x|^{-2-j}, \quad \mbox{for any} \  0\leq j\leq 2, \ |x| \geq   r_{0}
\ea
for some fixed $r_{0}>0$. The corresponding oscillating  functions $(w_\e^i, q_\e^i)$ are defined as follows: in cubes $\e Q_{k}$ that intersect with the boundary of $\Omega$,
\ba\label{def-vi-pi-1}
w_{\e}^{i} = e^{i}, \ q_\e^i = 0, \ \mbox{in $\e Q_{k} \cap \Omega$}, \quad \mbox{if} \ \e Q_{k} \cap \d \Omega \neq \emptyset;
\ea
and in cubes $\e Q_{k}$ contained in $\Omega$,
\ba\label{def-vi-pi-2}
w_{\e}^{i} &= e^{i}, \quad  q_\e^i = 0, \ &&\mbox{in $\e Q_{k} \setminus  B(\e x_{k},  \de_{4} \e)$}, \\
-\Delta w_{\e}^{i} +  \nabla q_\e^i &= 0, \quad \dive w_{\e}^{i} = 0,\ &&\mbox{in $ B(\e x_{k},  \de_{4} \e) \setminus  B(\e x_{k},  \de_{3} \e)$}, \\
w_{\e}^{i} (x) &=  w^{i} \bigg(\frac{x - \e x_k}{\e^{\a}}\bigg), \quad q_\e^i (x) = \frac{1}{\e^{\a}} q^{i}\bigg (\frac{x - \e x_k}{\e^{\a}}\bigg),\ &&\mbox{in $ B(\e x_{k},  \de_{3} \e) \setminus  T_{\e,k}$}, \\
w_{\e}^{i} &= 0, \quad  q_\e^i = 0, \ &&\mbox{in $T_{\e,k}$},
\ea
together with matching (Dirichlet) boundary conditions.

 We will frequently use the following estimates which are mostly taken from \cite{All90-1} and later refinements in \cite{HKS21, HLO26}. A detailed proof was given in Appendix of \cite{HLO26} except the  last pointwise estimates which follow from the decay estimates in \eqref{local-decay} and the local regularity near $T$.
\begin{proposition}\label{lem-local-1}
Let $1<\a<3$. Let $W_{\e} = (w_{\e}^{i})_{i=1,2,3}  \in W^{1,2}(\O; \R^{3 \times 3})$,  $Q_\e = (q_{\e}^{i})_{i=1,2,3} \in L_0^{2}(\O; \R^3)$. Then there exists a positive definite symmetric matrix $M_0 \in \R_{sym}^{3 \times 3}$ (named the permeability tensor) such that:
\begin{itemize}
\item $\|W_{\e} \|_{L^{\infty}(\O)} + \e^{\frac{3-\a}{2}} \big(\| \nabla W_{\e} \|_{L^{2}(\O)}  + \| Q_\e \|_{L^{2}(\O)}  \big) \leq C;$
\item $\dive w_{\e}^{i}   = 0 $ in $\O,$ \  $W_{\e}   = 0$ on ${T}_{\e, k}$, $W_{\e}   = \Id$ on $\e Q_{k}\setminus B(x_{\e,k}, \de_{4}\e)$, for each $k$;
\item for any $\phi \in C_{c}^{\infty}(\O; \R^3)$, and for any family $\{\gamma_{\e}\}_{\e>0}\subset W^{1,2}(\O;\R^{3})$ satisfying $ \gamma_{\e} = 0$ on the holes $ {T}_{\e, k}$ for all $k$ and 
$$
\gamma_{\e} \to \gamma \ \mbox{weakly in} \ L^{2}(\O), \qquad \e^{\frac{3-\a}{2}} \| \nabla \gamma_{\e} \|_{L^{2}(\O)}  \leq C, 
$$
there holds
$$
\e^{3-\a} \langle -\Delta W_{\e} + \nabla Q_\e , \phi \otimes \gamma_{\e} \rangle_{\O} \to \int_{\O} M_{0}\phi \cdot \gamma \dx;
$$

\item for any $q \in [1,\infty]$,  
\ba \label{estW-I}
\|W_\e - \Id\|_{L^q(\O)} \leq C \begin{cases}
    \e^{\min\{1, \frac{3}{q}\} (\a - 1)} & \text{if } q \neq 3,\\
    \e^{\a - 1} |\log \e|^\frac13 & \text{if } q=3;
\end{cases}
\ea

\item for any $q  \in ( \frac32, \infty]$,  
\ba\label{nabW}
\| \nabla^{j} W_{\e} \|_{L^{q}(\O)}  + \| \nabla^{j-1} Q_\e \|_{L^{q}(\O)}  \leq C  \e^{-j\a+\frac{3(\a-1)}{q}}, \quad  j=1,2;
\ea

\item there holds
\ba \label{We-Qe-eq}
\|\e^{3-\a}(-\Delta W_\e + \nabla Q_\e) - M_0\|_{W^{-1,2}(\O_\e)} \leq C \e;
\ea

\item $  | W_\varepsilon |   \leq   C \e^{\a-1}  , \  | \nabla W_\varepsilon |   \leq   C \e^{\a-2}   $  on $\e Q_{k}  \setminus B(x_{\e,k}\de_{3}\e)$; \quad  $  |\nabla Q_\varepsilon (x)| \leq  \frac{ C \e^{\a}} {(|x-x_{\e, k}|+\e^{\a})^3} $  on $\e Q_{k} $.

 \end{itemize}
\end{proposition}

\subsection{Restriction operator and Bogovskii operator in perforated domains}\label{sec:res-bog}

Different to the previous studies, in this paper, for the first time we employ the following construction of restriction operator, which is slightly modified from the one introduced by Diening, Feireisl, and the author in \cite{DFL17} which covers any $1< q < \infty$.   Let $\vu \in W_{0}^{1, q}(\Omega)$ with $1<q<\infty$.

In  accordance with hypotheses \eqref{def-holes1}, we introduce two cut-off functions $\chi_{\e,k}$ and $\phi_{\e,k}$ such that
\begin{equation}
\label{A1}
\chi_{\e,k} \in C^\infty_c (B(x_{\e,k}, \delta_4 \e )),\ \chi_{\e,k}|_{B(x_{\e,k}, \delta_3 \e)} = 1,\ 0\leq \chi_{\e,k}  \leq 1, \ 
\| \nabla \chi_{\e,k} \|_{L^\infty( \R^3)}\leq {C}{\e^{-1}},
\end{equation}
\begin{equation} \label{A2}
\phi_{\e,k} \in C^\infty_c (B(x_{\e,k}, \de_1 \e^\alpha )),\ \phi_{\e,k}|_{T_{\e,k}} = 1,\ 0 \leq \phi_{\e,k} \leq 1, \ 
\| \nabla \phi_{\e,k} \|_{L^\infty( \R^3)}\leq {C}{\e^{-\alpha}}.
\end{equation}

Denote
\[
D_{\e,k} = B(x_{\e,k}, \delta_4\e) \setminus \overline{ B(x_{\e,k}, \delta_3\e) },\   E_{\e,k} = B(x_{\e,k}, \delta_4\e)
\setminus T_{\e,k},\ F_{\e,k} = B(x_{\e,k}, \de_2 \e^\alpha) \setminus T_{\e,k}.
\]

Introduce
\ba\label{def-b-b}
&{\bf b}_{\e,k}(\vu) = \chi_{\e,k} \left( \vu - \left< \vu \right>_{D_{\e,k}} \right) \in W^{1,q}_0 (B(x_{\e,k}, \delta_4 \e); \R^3), \\
&\boldsymbol\beta_{\e,k} (\vu) = \phi_{\e,k} \left< \vu \right>_{D_{\e,k}} \in W^{1,q}_0 (B(x_{\e,k}, \de_2 \e^\alpha );  \R^3).
\ea

Revoking Poincar\' e's inequality
\[
\left\| \vu -  \left< \vu \right>_{D_{\e,k}} \right\|_{L^q (D_{\e,k})} \leq C \e \| \nabla \vu \|_{L^q(D_{\e,k})}
\]
and (\ref{A1}),
we estimate
\ba \label{est-bk-bk1}
&\left\| \nabla {\bf b}_{\e,k}(\vu) \right\|_{L^q (B(x_{\e,k}, \delta_4 \e))} \\
& \quad  \leq
\left\| \chi_{\e,k} \nabla \left( \vu -  \left< \vu \right>_{D_{\e,k}} \right) \right\|_{L^q (B(x_{\e,k}, \delta_4 \e))}  
+ \left\| \nabla \chi_{\e,k} \otimes \left( \vu -  \left< \vu \right>_{D_{\e,k}} \right) \right\|_{L^q (D_{\e,k})} \\
&\quad  \leq C \left( \| \nabla \vu \|_{L^q(B(x_{\e,k}, \delta_4 \e) )} + \e^{-1} \left\| \vu -  \left< \vu \right>_{D_{\e,k}}  \right\|_{L^q (D_{\e,k})} \right) 
\leq C \left\| \nabla \vu \right\|_{L^q(B(x_{\e,k}, \delta_4 \e))}.
\ea
Similarly, by virtue of (\ref{A2}) and Jensen's inequality,
\ba \label{est-bk-bk2}
\| \nabla \boldsymbol \beta_{\e,k} (\vu) \|_{L^q(B(x_{\e,k}, \de_2 \e^\alpha) ))} = \left\| \nabla \phi_{\e,k} \cdot \left< \vu \right>_{D_{\e,k}} \right\|_{L^q(B(x_{\e,k}, \de_2 \e^\alpha))}\\
\leq C \e^{ \left( \frac{3 } {q} - 1 \right) \alpha }  \left| \left< \vu \right>_{D_{\e,k}} \right| \leq C \e^{ \left( \frac{3 } {q} - 1 \right)\a -
\frac{3}{q} } \| \vu \|_{L^q(D_{\e,k})}.
\ea

Next, we recall the following result in \cite{DFL17}:
\begin{lemma}\label{lem-Bog1}
For any $1<q<\infty$, there exist a linear operator $\mathcal{B}_{E_{\e,k}}\,:\, L_0^q(E_{\e,k}) \to W_0^{1,q}(E_{\e,k}; \R^3)$ and a linear operator $\mathcal{B}_{F_{\e,k}}\,:\, L_0^q(F_{\e,k}) \to W_0^{1,q}(F_{\e,k}; \R^3)$ such that for any $f_1\in L_0^q(E_{\e,k})$ and any $f_2\in L_0^q(F_{\e,k})$, there holds
\ba\label{bog-E-F1}
&\Div \mathcal{B}_{E_{\e,k}}(f_1)=f_1,\quad \| \mathcal{B}_{E_{\e,k}}(f_1) \|_{W_0^{1,q}(E_{\e,k}; R^3)}\leq C \|f_1\|_{L^q(E_{\e,k})},\\
&\Div \mathcal{B}_{F_{\e,k}}(f_2)=f_2,\quad \| \mathcal{B}_{F_{\e,k}}(f_2) \|_{W_0^{1,q}(F_{\e,k}; R^3)}\leq C \|f_2\|_{L^q(F_{\e,k})}.
\ea

\end{lemma}

  There are several ways how to construct the operators $\mathcal{B}_{E_{\e,k}}$, $\mathcal{B}_{F_{\e,k}}$. We can use the construction of
Galdi \cite[Chapter 3]{Galdi-book} that mimics the original Bogovskii's proof. Note that this procedure yields indeed the operators with the corresponding
norm independent of $\e$ and $k$, see Galdi \cite[Chapter 3]{Galdi-book}. Alternatively, we observe that
both $E_{\e,k}$ and $F_{\e,k}$ are uniform families of John domains, whence the desired construction can be found in \cite{ADM} and \cite{DRS}. In the case
$1<q<3$, Lemma \ref{lem-Bog1} can be also shown by modifying the arguments of Allaire \cite[Lemma 2.2.4]{{All90-1}}.

\medskip

We now define a restriction type operator in the following way:
\ba\label{restr-1}
R_\e (\vu) := \vu & - \sum_{k\in K_{\e}}  \left({\bf b}_{\e,k}(\vu) - {\mathcal B}_{E_{\e,k}} \big( \Div {\bf b}_{\e,k} (\vu) + \frac{1}{|E_{\e, k}| }\int_{T_{\e, k}} \dive \vu \,\dx \big) \right)\\
 & -\sum_{k\in K_{\e}}  \left(\boldsymbol\b_{\e,k}(\vu) -{\mathcal B}_{F_{\e,k}}(\Div \boldsymbol\b_{\e,k}(\vu)) \right).
\ea
This operator is exactly the one in \cite{DFL17} except we add   $\frac{1}{|D_{\e, k}| }\int_{T_{\e, k}} \dive \vu \,\dx$ to $\Div {\bf b}_{\e,k} (\vu) $ for the underlying function of the Bogovskii operator ${\mathcal B}_{E_{\e,k}}$, in order to make sure the zero average property: 
\ba\label{mod-B-ave}
\int_{E_{\e, k} }\Div {\bf b}_{\e,k} (\vu)  \, \dx = \int_{ B(x_{\e,k}, \delta_4 \e) }\Div {\bf b}_{\e,k} (\vu)  \, \dx  - \int_{T_{\e, k} }\Div {\bf b}_{\e,k} (\vu)  \, \dx  = - \int_{T_{\e, k} }\Div  \vu  \, \dx.
\ea
In the following proposition, we collect the properties of this restriction operator, which are mostly taken from \cite{DFL17}:
\begin{proposition}\label{lem-res} Let $\O$ and $\O_\e$ be given in Section \ref{sec:domain}. Let $1 < q < \infty$. Then the restriction operator $R_{\e}$ defined by \eqref{restr-1} is a linear operator from $ W_0^{1,q}(\O;\R^3)$ to $W_0^{1,q}(\O_\e;\R^3)$ such that
\ba\label{pt-res}
&\uu \in W_0^{1,q}(\O;\R^3),\  \dive \uu =0 \ \mbox{on the holes} \ \bigcup_{k\in K_{\e}} T_{\e, k} \Longrightarrow \dive R_\e (\uu) = \dive \vu \ \mbox{in} \ \O_\e,\\
&\uu \in W_0^{1,q}(\O;\R^3)\Longrightarrow \|\nabla R_\e(\uu)\|_{L^q(\O_\e)}  \leq C \, \big( \|\nabla \uu\|_{L^q(\O)}+\e^{\frac{(3-q)\a-3}{q}} \|\uu\|_{L^q(\O)}\big).
\ea

\end{proposition}

\begin{proof}[Proof of Proposition \ref{lem-res}] It is straightforward to check that $R_{\e}$ is a linear operator from $ W_0^{1,q}(\O;\R^3)$ to $W_0^{1,q}(\O_\e;\R^3)$ and satisfies property $\eqref{pt-res}_{1}$.

By \eqref{est-bk-bk1}--\eqref{bog-E-F1}, we estimate
\ba\label{pt-res-1}
&\left\| \nabla\left({\bf b}_{\e,k}(\vu) - {\mathcal B}_{E_{\e,k}} \big( \Div {\bf b}_{\e,k} (\vu) + \frac{1}{|E_{\e, k}| }\int_{T_{\e, k}} \dive \vu \,\dx \big) \right) \right\|_{L^{q}(B(x_{\e, k}, \de_{4} \e))} \\
& \quad \leq C \left\| \nabla \vu \right\|_{L^q(B(x_{\e,k}, \delta_4 \e))} + C \left\|  \frac{1}{|D_{\e, k}| }\int_{T_{\e, k}} \dive \vu \,\dx \right\|_{L^q(B(x_{\e,k}, \delta_4 \e))}\\
& \quad \leq C \left\| \nabla \vu \right\|_{L^q(B(x_{\e,k}, \delta_4 \e))} + C \e^{3(\a -1)(1-\frac 1q)}   \| \dive \vu\|_{L^{q}(T_{\e,k})} \\
&  \quad  \leq  C \left\| \nabla \vu \right\|_{L^q(B(x_{\e,k}, \delta_4 \e))} 
\ea
and
\ba\label{pt-res-2}
\left\| \nabla\left(\boldsymbol\b_{\e,k}(\vu) -{\mathcal B}_{F_{\e,k}}(\Div \boldsymbol\b_{\e,k}(\vu)) \right) \right\|_{L^{q}(B(x_{\e, k}, \de_{2} \e^{\a}))} &   \leq C \left\| \nabla \boldsymbol\b_{\e,k}(\vu)  \right\|_{L^q(B(x_{\e,k}, \delta_2 \e^{\a}))} \\
& \leq C \e^{ \left( \frac{3 } {q} - 1 \right)\a - \frac{3}{q} } \| \vu \|_{L^q(D_{\e,k})}.
\ea
The estimate $\eqref{pt-res}_{2}$ following from \eqref{pt-res-1}-\eqref{pt-res-2} and the fact
$$
B(x_{\e,k}, \delta_4 \e ) \cap B(x_{\e,k'}, \delta_4 \e ) =\emptyset,\quad \mbox{whenever $k\neq k'$}.
$$

\end{proof}

We next recall the definition of the Bogovskii type operator ${\mathcal B}_\e$ in \cite{DFL17}:  for any $f\in L^{q}_{0}(\Omega_{\e})$ with $q\in (1, \infty)$, define
\be\label{def-B-e}
{\mathcal B}_\e(f):=   R_\e ({\mathcal B}_\O (\tilde f))= R_\e \circ {\mathcal B}_\O \circ E (f),
\ee
where $R_{\e}$ is the restriction operator defined in \eqref{restr-1}, $\CalB_{\Omega}$ is the classical Bogovskii operator in $\Omega$ (see Lemma \ref{lem-bogov}), and $\tilde f  = E(f)$ is the zero extension of $f$ in $\Omega$.  We recall the following result:
\begin{proposition}(\cite[Theorem 2.3]{DFL17})\label{lem-bog} Let $\O_\e$ be the domain defined in  Section \ref{sec:domain}. Then for any $1<q<\infty$,   $\CalB_\e$ defined by \eqref{def-B-e} is a linear operator from $L_0^{q}(\O_\e)$ to $W_0^{1,q}(\O_\e;\R^3)$ such that for any $f\in L_0^{q}(\O_\e)$,
\ba\label{pt-bog}
&\dive \CalB_\e(f) =f \ \mbox{in} \ \O_\e,\\
&\|\nabla\CalB_\e(f)\|_{L^{q}(\O_\e;\R^{3\times 3})}\leq C\, \left(1+\e^{\frac{(3-q)\a-3}{q}}\right)\|f\|_{L^q(\O_\e)}.
\ea

\end{proposition}

\section{Estimates and extensions}

For any fixed $\e>0$, we know from Remark \ref{rem-exi} that there exits a renomalized weak solution $(\vr_\e, \vu_\e)$ in the sense of Definition \ref{def-weaksol} in  $\O_\e$. Moreover, under the assumption $2\leq \g < 3$, we have
\be\label{est-0}
\vr_\e \in L^{\b} (\Omega_\e),\quad \vu_\e\in W_0^{1,2}(\Omega_\e), \quad \b := \b(\g) = 3(\gamma-1).
\ee
The goal of this section is to derive uniform bounds for $\vr_\e, \vu_\e$ and a proper extension of the pressure.

By energy inequality \eqref{wk-energy},  Poincar\'e's inequality in Lemma \ref{lem-poincare}, and Korn's inequality in Lemma \ref{lem-Korn}, we have
\ba\label{est-u-1}
&\|\nabla \vu_\e\|_{L^2(\O_\e)}^2 \leq C  \|\vr_\e\|_{L^2(\O_\e)}  \|\vu_\e\|_{L^2(\O_\e)}\leq C \e^{\frac{3-\a}{2}}  \|\vr_\e\|_{L^2(\O_\e)} \|\nabla \vu_\e\|_{L^2(\O_\e)}, \\
&\|\nabla \vu_\e\|_{L^2(\O_\e)}^2 \leq C  \|\vr_\e\|_{L^\frac{6}{5}(\O_\e)}  \|\vu_\e\|_{L^6(\O_\e)}\leq  C \|\vr_\e\|_{L^\frac{6}{5}(\O_\e)}   \|\nabla \vu_\e\|_{L^2(\O_\e)}.
\ea
This implies, together with Lemma \ref{lem-poincare}, that
\ba\label{est-u-2-new}
&\|\nabla \vu_\e\|_{L^2(\O_\e)} \leq C \e^{\frac{3-\a}{2}}  \|\vr_\e\|_{L^2(\O_\e)}, \quad  &&\|\vu_\e\|_{L^2(\O_\e)} \leq C \e^{3-\a}  \|\vr_\e\|_{L^2(\O_\e)}, \\
&\|\nabla \vu_\e\|_{L^2(\O_\e)} \leq C  \|\vr_\e\|_{L^\frac{6}{5}(\O_\e)}, \quad &&\|\vu_\e\|_{L^2(\O_\e)} \leq C \e^{\frac{3-\a}{2}}   \|\vr_\e\|_{L^\frac{6}{5}(\O_\e)}.
\ea
By  interpolation,  
\ba\label{est-u-2}
  &\e^{- \frac{3-\a}{2}} \|\nabla \vu_\e\|_{L^2(\O_\e)}  + \e^{-(3-\a)}  \|\vu_\e\|_{L^2(\O_\e)} \leq C  \|\vr_\e\|_{L^1(\O_\e)}^{1-\frac{\b'}{2}} \| \vr_{\e}\|_{L^\b(\O_\e)}^{\frac{\b'}{2}}  \leq  C M^{1-\frac{\b'}{2}}  \| \vr_{\e}\|_{L^\b(\O_\e)}^{\frac{\b'}{2}}, \\
    & \|\nabla \vu_\e\|_{L^2(\O_\e)}  + \e^{- \frac{3-\a}{2}}  \|\vu_\e\|_{L^2(\O_\e)} \leq C  \|\vr_\e\|_{L^1(\O_\e)}^{1-\frac{\b'}{6}} \| \vr_{\e}\|_{L^\b(\O_\e)}^{\frac{\b'}{6}}  \leq  C M^{1-\frac{\b'}{6}}  \| \vr_{\e}\|_{L^\b(\O_\e)}^{\frac{\b'}{6}},
\ea
where $\b' = \frac{\b}{\b-1} = \frac{3\g-3}{3\g-4}$, and $M>0$ is the upper bound of total mass $M_{\e} = \int_{\Omega_{\e}} \vr_{\e} \, \dx.$
\subsection{Uniform estimates for the density and velocity}

Let $\theta :=  \b - \g = 2\g - 3$ and define
\be\label{test-Be}
\varphi_\e:=\mathcal{B}_\e\left(\vr_\e^{\th} - \langle \vr_\e^{\th}\rangle\right), \quad  \langle \vr_\e^{\th}\rangle:= \frac{1}{|\Omega_\e|}\intOe {\vr_\e^{\th}},
\ee
where $\mathcal{B}_\e$ is the Bogovskii's operator introduced in Proposition \ref{lem-bog}. Then there holds for any $1<q<\infty$:
\be\label{est-Be-varphi}
\dive \varphi_\e = \vr_\e^{\th} - \langle \vr_\e^{\th}\rangle,\quad  \|\nabla \varphi_\e\|_{L^{q}(\Omega_\e)}\leq  C (1 + \e^{\frac{(3-q)\a-3}{q}} )\|\vr_\e\|_{L^{q\th }(\Omega_\e)}^\th.
\ee

Choosing $\varphi_\e$ as a test function in \eqref{wk-eq2} gives
\be\label{p-r-Be}
\int_{\O_\e} p(\vr_\e) \vr_\e^\th \,\dx =  \int_{\O_\e}  \vr_\e^\b \,\dx = \sum_{j=1}^4 I_j
\ee
with
\ba\label{Ij-Be}
&I_1 : = \int_{\O_\e} p(\vr_\e) \langle \vr_\e^{\th}\rangle \,\dx, \quad &&I_2:= \int_{\O_\e} \vr_\e \vu_\e \otimes \vu_\e : \nabla \varphi_\e \,\dx,\\
&I_3:= \int_{\O_\e} \SSS(\nabla \vu_\e) : \nabla \varphi_\e \,\dx,\quad && I_4:= \int_{\O_\e} \vr_\e \vf_\e \cdot \varphi_\e \,\dx.
\ea

For $I_1$, due to the fact $\th = 2\g -3 <\g$ for any $\g\in [2,3)$,  by interpolation,  we have
\ba\label{I1-Be}
|I_1 | \leq C \|\vr_\e\|_{L^{\g}(\Omega_\e)}^{\g}  \|\vr_\e\|_{L^{\th}(\Omega_\e)}^{\th} & \leq C \|\vr_\e\|_{L^{1}(\Omega_\e)}^{\g\kappa_1} \|\vr_\e\|_{L^{\b}(\Omega_\e)}^{\g(1-\kappa_1)} \|\vr_\e\|_{L^{1}(\Omega_\e)}^{\th\kappa_2} \|\vr_\e\|_{L^{\b}(\Omega_\e)}^{\th(1-\kappa_2)}   \leq   C \|\vr_\e\|_{L^{\b}(\Omega_\e)}^{\b -  \g \k_{1} - \th \k_{2}}
\nn \ea
 for some $\k_1 , \k_{2} \in (0,1)$.

\medskip

For $I_2$, by \eqref{est-u-2}, \eqref{est-Be-varphi} and Sobolev embedding, we have
\ba\label{I2-Be1}
| I_2| &\leq C \|\vr_\e\|_{L^{\b}(\Omega_\e)}\|\vu_\e\|_{L^{6}(\Omega_\e)}^{2} \|\nabla\varphi_\e\|_{L^{q}(\Omega_\e)} \\
&\leq C \|\vr_\e\|_{L^{\b}(\Omega_\e)}\|\nabla \vu_\e\|_{L^{2}(\Omega_\e)}^{2} \|\nabla\varphi_\e\|_{L^{q}(\Omega_\e)} \\
&\leq C \|\vr_\e\|_{L^{\b }(\Omega_\e)} \e^{3-\a} \|\vr_\e\|_{L^{2}(\Omega_\e)}^2  \e^{\frac{(3-q)\a-3}{q}} \|\vr_\e\|_{L^{\b}(\Omega_\e)}^\th\\
& \leq C \e^{(3-2\a) + \frac{ 3(\a -1)}{q}} \|\vr_\e\|_{L^{\b}(\Omega_\e)}^{1+\th + 2\kappa_{3}} \|\vr_\e\|_{L^{1}(\Omega_\e)}^{2(1 - \kappa_{3})}
\ea
and
\ba\label{I2-Be2}
| I_2 | &\leq C \|\vr_\e\|_{L^{\b}(\Omega_\e)}\|\vu_\e\|_{L^{6}(\Omega_\e)}^{2} \|\nabla\varphi_\e\|_{L^{q}(\Omega_\e)} \\
&\leq C \|\vr_\e\|_{L^{\b}(\Omega_\e)}\|\nabla \vu_\e\|_{L^{2}(\Omega_\e)}^{2} \|\nabla\varphi_\e\|_{L^{q}(\Omega_\e)} \\
&\leq C \|\vr_\e\|_{L^{\b }(\Omega_\e)} \e^{\frac{3-\a}{2}} \|\vr_\e\|_{L^{\frac 65}(\Omega_\e)}^2  \e^{\frac{(3-q)\a-3}{q}} \|\vr_\e\|_{L^{\b}(\Omega_\e)}^\th\\
& \leq C \e^{3(\frac 1q - \frac 12) (\a - 1) }\|\vr_\e\|_{L^{\b}(\Omega_\e)}^{1+\th + 2\kappa_{4}} \|\vr_\e\|_{L^{1}(\Omega_\e)}^{2(1 - \kappa_{4})},
\ea
where
\ba\label{q-k3-k4}
\frac{1}{\b} + \frac{1}{3} + \frac{1}{q} = 1, \quad \frac{1}{2} = 1-\kappa_{3} + \frac{\k_{3}}{\b}, \quad \frac{5}{6} = 1-\kappa_{4} + \frac{\k_{4}}{\b}
\ea
implying
\ba\label{q-k3-k4-2}
q = \frac{\b}{\th}, \quad \kappa_{3} = \frac{\b'}{2}, \quad  \kappa_{4} = \frac{\b'}{6}.
\ea
By interpolation, 
\ba\label{I2-Be3}
| I_2| &\leq C \e^{\frac{(3-q)\a-3}{q}}  \e^{t (3-\a)} \e^{\frac{(1-t) (3-\a)}{2}}   \|\vr_\e\|_{L^{\b}(\Omega_\e)}^{1+\th + 2\kappa_{3}t + 2\kappa_{4} (1-t)} , \quad \mbox{for any} \ 0\leq t \leq 1.
\ea

We introduce the following lemma: 
\begin{lemma}\label{lem-t} Let $2 \leq \g <3 $ and $1<\a<\frac 32$. There exists $t\in (0,1]$ such that
$$
\frac{(3-q)\a-3}{q} + t (3-\a) + \frac{(1-t) (3-\a)}{2} >0, \quad  1+\th + 2\kappa_{3}t + 2\kappa_{4} (1-t) <\beta.
$$

\end{lemma}

\begin{proof}[Proof of Lemma \ref{lem-t}]  We compute 
\ba
 \beta-(1+\th + 2\kappa_{3}t + 2\kappa_{4} (1-t))  =  \gamma - 1 - \frac{\b'}{3} - \frac{2\b' t}{3}.
\ea
To ensure $1+\th + 2\kappa_{3}t + 2\kappa_{4} (1-t) <\beta$, it is sufficient to choose $t$ such that
\ba
t < \frac{3(\g - 1)}{2\b'} - \frac{1}{2} = \frac{\b}{2} - 1 = \frac{3\g - 5}{2}.
\ea
For $\g > \frac{7}{3}$ such that $\frac{3\g - 5}{2} >1$, we may choose $t=1$ and then 
$$
\frac{(3-q)\a-3}{q} + t (3-\a) + \frac{(1-t) (3-\a)}{2}  = (3-2\a) + \frac{ 3(\a -1)}{q} >0.
$$

For $\g \in [2, \frac{7}{3}]$, denote $t_{0} = \frac{\b}{2} - 1 =  \frac{3\g - 5}{2}$. Then
\ba
& \frac{(3-q)\a-3}{q} + t_{0} (3-\a) + \frac{(1-t_{0}) (3-\a)}{2}   \\
& \quad  = \frac{(3-q)\a-3}{q} + \frac{(1+t_{0})(3-\a)}{2} \\
& \quad = \frac{1}{4(\g-1)} \left[ (9\g^{2} - 26\g + 21) - (3\g^{2} -10\g+ 11) \a \right]\\
& \quad > \frac{1}{4(\g-1)} \left[ (9\g^{2} - 26\g + 21) -  \frac{3}{2}   (3\g^{2} -10\g+ 11)\right] \\
&  \quad = \frac{1}{8(\g-1)}  (9\g^{2} - 22\g + 9)   = \frac{9}{8(\g-1)}  (\g - \g_{1}) (\g - \g_{2})  >0,
\ea
where the two roots
$$
\g_{1} = \frac{22+\sqrt{160}}{18} \approx 1.92, \quad \g_{2} = \frac{22-\sqrt{160}}{18} \approx 0.52.
$$
By continuity, there exists $t< t_{0}$ such that  $\frac{(3-q)\a-3}{q} + t (3-\a) + \frac{(1-t) (3-\a)}{2} >0$. 

\end{proof}
A direct consequence of Lemma  \ref{lem-t} is the following:
\ba\label{I2-Be}
| I_2| &\leq C   \|\vr_\e\|_{L^{\b}(\Omega_\e)}^{\b - \kappa_{5}} , \quad \mbox{for some} \ \kappa_{5}>0.
\ea

\medskip

For $I_3$, by \eqref{est-u-2} and \eqref{est-Be-varphi}, we have
\ba\label{I3-Be}
|I_3| &\leq C \|\nabla \vu_\e\|_{L^{2}(\Omega_\e)}\|\nabla \varphi_\e\|_{L^{2}(\Omega_\e)} \leq C \e^{\frac{3-\a}{2}} \|\vr_\e\|_{L^{2}(\Omega_\e)} \e^{\frac{\a-3}{2}} \|\vr_\e\|_{L^{2\th}(\Omega_\e)}^\th \leq C \|\vr_\e\|_{L^{\b}(\Omega_\e)}^{\b - 1},
\ea
where we used the following  fact for any $ \g \in [2,3)$:
$$
2\th = 4\g - 6 = 3\g - 3 + \g -3 < 3\g - 3 = \b, \quad 1 + \th = 2\g -2   =  \b - (\g - 1)  \leq \b - 1.
$$
Similarly, for $I_4$,
\ba\label{I4-Be}
|I_4| &\leq C \|\vr_\e\|_{L^{2}(\Omega_\e)} \|\varphi_\e\|_{L^{2}(\Omega_\e)} \leq C \|\vr_\e\|_{L^{2}(\Omega_\e)} \|\vr_\e\|_{L^{2\th}(\Omega_\e)}^\th  \leq  C \|\vr_\e\|_{L^{\b}(\Omega_\e)}^{\b-1}.
\ea

By \eqref{p-r-Be}--\eqref{I4-Be}, we deduce
\be\label{est-r-1}
\|\vr_\e\|_{L^{\b}(\Omega_\e)}^{\b} \leq C (1+ \|\vr_\e\|_{L^{\b}(\Omega_\e)}^{\b-\k})\quad \mbox{for some $\k>0$}.
\ee
This implies
\be\label{est-r-2}
\|\vr_\e\|_{L^{\b}(\Omega_\e)} \leq C.
\ee
Together with \eqref{est-u-2}, we obtain
\be\label{est-u-3}
\|\nabla \vu_\e\|_{L^2(\O_\e)} \leq C \e^{\frac{3-\a}{2}}, \quad \|\vu_\e\|_{L^2(\O_\e)} \leq C \e^{3-\a}.
\ee
Thus the zero extension $\e^{\a- 3}\tilde \vu_{\e} \to \vu$ weakly in $L^{2}(\Omega)$.

\subsection{Extension of the pressure}\label{sec:ext-p}

An extension $\tilde p_{\e}$ of the pressure $p_\e = p(\vr_\e)$ will be defined by employing the dual formulation and the restriction operator. Unlike in  \cite{Tartar1, All90-1, All90-2, Lu2026}, we shall employ the new restriction operator $R_\e$ given in Proposition \ref{lem-res} due to the low  integrality for the density for the case $2\leq \g <3$,  and it is more tricky to handle the terms related to the convection compared to the previous work \cite{Lu2026}.  

Here we shall employ the new restriction operator $R_\e$ given in Proposition \ref{lem-res} and define $\tilde P_\e$ as
\be\label{def-tp}
 \langle \tilde P_\e,   \varphi \rangle_\O : =   \langle \nabla p_\e,   R_\e(\varphi) \rangle_{\O_\e}, \quad \forall \, \varphi \in C_{c}^{\infty}(\Omega;\R^{3}).
\ee
Then, by the weak formulation \eqref{wk-eq2}, we have
 \be\label{est-tp1}
 \langle \tilde P_\e,   \varphi \rangle_\O = \intOe{ \vr \vu \otimes \vu : \nabla R_\e(\varphi) - \SSS(\nabla \vu) : \nabla R_\e(\varphi) + \vr \vf\cdot R_\e(\varphi)}.
\ee
By \eqref{est-r-2}--\eqref{est-u-3}, Lemma \ref{lem-poincare} and Proposition \ref{lem-res}, we have
 \ba\label{est-tp2}
 \langle \tilde P_\e,   \varphi \rangle_\O & \leq C  \|\vr_\e\|_{L^{\b}(\Omega_\e)}\|\vu_\e\|_{L^{6}(\Omega_\e)}^{2} \|\nabla R_\e(\varphi)\|_{L^{q}(\Omega_\e)}  \\
  & \quad +  C \|\nabla \vu_\e\|_{L^{2}(\Omega_\e)} \|\nabla R_\e(\varphi)\|_{L^{2}(\Omega_\e)} + C \|\vr_\e\|_{L^{2}(\Omega_\e)} \|R_\e(\varphi)\|_{L^{2}(\Omega_\e)}\\
 & \leq C   \e^{3-\a}  \big( \|\nabla \varphi\|_{L^q(\O)}+\e^{\frac{(3-q)\a-3}{q}} \|\varphi\|_{L^q(\O)}\big) \\
 & \quad  + C \e^{\frac{3-\a}{2}}  \big( \|\nabla \varphi\|_{L^2(\O)}+\e^{\frac{\a-3}{2}} \|\varphi\|_{L^2(\O)}\big) + C \e^{\frac{3-\a}{2}}  \big( \|\nabla \varphi\|_{L^2(\O)}+\e^{\frac{\a-3}{2}} \|\varphi\|_{L^2(\O)}\big)\\
 &\leq C   \e^{3-\a}  \big( \|\nabla \varphi\|_{L^q(\O)}+\e^{\frac{(3-q)\a-3}{q}} \|\varphi\|_{L^q(\O)}\big)  + C \big(\e^{\frac{3-\a}{2}} \|\nabla \varphi\|_{L^2(\O)} + \|\varphi\|_{L^2(\O)}\big)\\
 & \leq C \|\varphi\|_{W^{1,q}(\Omega)},
\ea
where $q = \frac{\b}{\th} = \frac{3\g-3}{2\g-3}\in (2,3]$ and the power
$$
\e^{3-\a} + \e^{\frac{(3-q)\a-3}{q}} = \e^{3-2\a} \e^{\frac{3(\a - 1)}{q}}>0.
$$
This indicates that $\tilde P_\e \in W^{-1,q'}(\O;\R^3)$. By $\eqref{pt-res}_{1}$, we have that, for any $\varphi \in C_c^\infty(\O;\R^3), \ \dive \varphi =0$, there holds $\dive R_{\e}(\varphi) = 0$ and then $\langle \tilde P_\e,   \varphi \rangle_\O =0$. Therefore,  there exists $\hat p_\e \in L_{0}^{q'}(\O)$ such that $\tilde P_\e  = \nabla \hat p_\e$. We now estimate $\hat p_\e$ by employing the classical Bogovskii's operator $\CalB_\O$ on $\O$ (see Lemma \ref{lem-bogov}). Let $\phi \in C_c^\infty(\O)$. By \eqref{est-tp2}, we have
\ba\label{est-tp-p-hat-1}
\langle \hat p_\e, \phi \rangle_\O & = \langle \hat p_\e, \phi-\langle \phi \rangle_\O \rangle_\O = \langle \hat p_\e, \dive \CalB_\O(\phi-\langle \phi \rangle_\O) \rangle_\O = \langle \nabla \hat p_\e, \CalB_\O(\phi-\langle \phi \rangle_\O) \rangle_\O \\
& \leq C   \| \CalB_\O(\phi-\langle \phi \rangle_\O)\|_{W^{1,q}(\O)}\leq C  \|\phi-\langle \phi \rangle_\O\|_{L^{q}(\O)}\leq C \|\phi\|_{L^{q}(\O)}.
\ea
This implies that
\ba\label{est-tp-p-hat-2}
\|\hat p_\e \|_{L^{q'}(\O)}\leq C.
\ea
We next show that $\hat p_{\e}$ coincide with $p_{\e} = \vr_{\e}^{\g}$ up to a constant in $\Omega_{\e}$.  Let $\phi_{\e} \in C_{c}^{\infty}(\Omega_{\e})$ with $\int_{\Omega_{\e}} \phi_{\e} \, \dx = 0$.  Then
\ba\label{pe=hatpe}
\langle p_{\e}, \phi_{\e}\rangle_{\Omega_{\e}}  & = \langle p_{\e}, \dive \CalB_{\e}(\phi_{\e})\rangle_{\Omega_{\e}}    =  \langle p_{\e}, \dive R_{\e} (\CalB_{\Omega}(\tilde \phi_{\e}))\rangle _{\Omega_{\e}}   =  - \langle \nabla p_{\e},   R_{\e} (\CalB_{\Omega}(\tilde \phi_{\e}))\rangle_{\Omega_{\e}}  \\
& =  - \langle \nabla \hat p_{\e},    \CalB_{\Omega}(\tilde \phi_{\e})\rangle_{\Omega} =  \langle  \hat p_{\e},  \dive  \CalB_{\Omega}(\tilde \phi_{\e})\rangle_{\Omega}  = \langle  \hat p_{\e},    \tilde \phi_{\e} \rangle_{\Omega}  = \langle  \hat p_{\e},    \phi_{\e} \rangle_{\Omega_{\e}}.
\ea
This implies,  up to a constant $C_\e$, that
\be\label{pt-tp3}
\hat p_\e + C_\e = p_\e = \vr_\e^\g \quad \mbox{in} \ \O_\e.
\ee
By \eqref{est-r-2}, \eqref{est-tp-p-hat-2} and \eqref{pt-tp3}, we have
$$
|C_\e |  = \frac{1}{|\O_\e|} \left| \int_{\O_\e}  \vr_\e^\g -\hat  p_\e \,\dx \right|  \leq C.
$$
This means that the constant $C_\e$ is uniformly bounded in $\e$. Our desired extension of the pressure $p_\e = \vr_\e^\g$ is given by $\tilde p_\e := \hat p_\e + C_\e $ satisfying:
\be\label{def-tp0}
\|\tilde p_\e\|_{L^{q'}(\O)}\leq C, \  \langle \nabla \tilde p_\e,   \varphi \rangle_\O  =   \langle \nabla p_\e,   R_\e(\varphi) \rangle_{\O_\e}, \quad \tilde p_\e  = p_\e = \vr_\e^\g \quad \mbox{in} \ \O_\e.
\ee

\medskip

By \eqref{est-tp2} and \eqref{def-tp0},  there holds for any $\varphi\in C^\infty_c(\Omega;\R^{3})$ that
 \ba\label{est-tp4}
 \langle \nabla \tilde p_{\e},   \varphi \rangle_\O \leq C   \e^{3-\a}  \big( \|\nabla \varphi\|_{L^q(\O)}+\e^{\frac{(3-q)\a-3}{q}} \|\varphi\|_{L^q(\O)}\big)  + C \big(\e^{\frac{3-\a}{2}} \|\nabla \varphi\|_{L^2(\O)} + \|\varphi\|_{L^2(\O)}\big).
\ea
This gives the following decomposition
\begin{equation}\label{est-tp5}
\tilde{p}_\e = \tilde p^{(1)}_\e + \e^{\frac{3-\a}{2}}  \tilde p^{(2)}_\e + \e^{3-\a}  \tilde p^{(3)}_\e + \e^{3-\a} \e^{\frac{(3-q)\a-3}{q}} \tilde p^{(4)}_\e,
\end{equation}
with
\ba\label{est-tp6}
 \|\tilde p^{(1)}_\e\|_{W^{1,2}(\O)}  +  \|\tilde p^{(2)}_\e\|_{L^2(\O)} +  \|\tilde p^{(3)}_\e\|_{L^{q'}(\O)} +  \|\tilde p^{(4)}_\e\|_{W^{1,q'}(\O)} \leq C.
 \ea

Consequently, there is $ \tilde p\in W^{1,2}(\O)$ such that
\be\label{est-tp7}
\tilde p_\e \to  \tilde  p \ \mbox{strongly in} \   L^{q'}(\O), \quad \tilde  p_\e^{(1)} \weakto \tilde p \ \mbox{weakly in} \   W^{1,2}(\O).
\ee

\subsection{Strong convergence of the density}\label{sec:st-density}

Let $\tilde \vr_\e$ be the zero extension of $\vr_\e$ in $\O$. Then, by the estimates in \eqref{est-r-2}, we have
\be\label{conv-r-1}
\tilde \vr_\e \rightharpoonup \vr \  \mbox{weakly in} \   L^{\b}(\O),\quad \tilde \vr_\e^\g \rightharpoonup \overline{ \vr^\g} \  \mbox{weakly in} \   L^{\frac{\b}{\g}}(\O).
\ee

We claim that $\tilde p = \overline{\vr^\g}$ a.e. in $\O$. Let $\phi \in C_c^\infty(\O)$ be an arbitrary function. By \eqref{def-tp0}, \eqref{est-tp5}, \eqref{conv-r-1}, and the assumption $\a>1$, we have that
\ba\label{conv-r-4}
\int_\O ( \tilde p - \overline{\vr^\g} )\phi \,\dx & = \lim_{\e\to 0} \int_\O ( \tilde p_\e - \tilde \vr_\e^\g )\phi \,\dx = \lim_{\e\to 0} \int_{\O\setminus \O_\e} ( \tilde p_\e - \tilde \vr_\e^\g )\phi \,\dx \\
 &\leq C  \lim_{\e\to 0} \|\tilde p_\e - \tilde \vr_\e^\g\|_{L^{\frac{\b}{\g}}(\O)} |\O\setminus \O_\e|^{\frac{1}{(\frac{\b}{\g})'}} \leq C  \lim_{\e\to 0} \e^{\frac{3(\a-1)}{(\frac{\b}{\g})'}} =0,
\ea
which implies indeed $\tilde p = \overline{\vr^\g}$ a.e. in $\O$.

By the strong convergence shown in \eqref{est-tp5} and the property shown in \eqref{def-tp0}, we have that
\be\label{conv-r-3}
\tilde \vr_\e^{\g+1} = \tilde \vr_\e \tilde p_\e  \rightharpoonup \vr \tilde p \  \mbox{weakly in} \   L^{\frac{\b}{\g+1}}(\O).
\ee
Noticing that $s\to s^{\frac{\g+1}{\g}}$ is convex in $s\in [0,\infty)$ gives
\be\label{conv-r-5}
\tilde \vr_\e^{\g+1}  = \left(\tilde \vr_\e^{\g} \right)^{\frac{\g+1}{\g}} \rightharpoonup \overline{\left(\tilde \vr_\e^{\g} \right)^{\frac{\g+1}{\g}}} \geq \left(\overline{\vr^\g}\right)^{\frac{\g+1}{\g}}.
\ee
Thus, by \eqref{conv-r-3}, \eqref{conv-r-5} and the fact $\tilde p = \overline{\vr^\g}$, we obtain
$
 \vr \tilde p \geq \tilde p^{\frac{\g+1}{\g}}
$
which is equivalent to $ \tilde p = \overline{\vr^\g} \leq \vr^\g$. Together with the convexity of the function $s\to s^\g$ in $s\in [0,\infty)$, we finally deduce
\be\label{conv-r-f}
  \tilde p = \overline{\vr^\g} = \vr^\g, \quad \tilde \vr_\e \to \vr \ \mbox{srtongly in} \ L^{\b}(\O).
\ee
Moreover, from \eqref{est-tp7} we obtain that $ \tilde p  = \vr^\g \in W^{1,2}(\O)$.


\section{Mollification of the density}\label{sec:mollif}
 We recall the following key lemma which is mostly taken from \cite{Lu2026};  an additional estimate for $\| \nabla Z_{\e}  \|_{L^{6}(\R^{3})}$ is given. We also briefly give the proof  for completeness. 
\begin{lemma}\label{lem-molli-pressure} There exists $Z_{\e} \in C^{\infty}(\R^{3})$ such that $Z_{\e}$ is constant on $B(x_{\e,k}, \de_{3} \e)$ for each $k$,  and there holds the following estimates:
\ba\label{est-Ze}
\|Z_{\e} \|_{W^{1,2}(\R^{3})} \leq C, \quad \| Z_{\e} - \tilde p^{(1)}_{\e} \|_{L^{2}(\Omega)} \leq C \e, \quad \| \nabla Z_{\e}  \|_{L^{6}(\R^{3})} \leq C \e^{-1}.\ea

\end{lemma}

\begin{proof}[Proof of Lemma \ref{lem-molli-pressure} ] 

For the $O(1)$ part $\tilde p_{\e}^{(1)} \in W^{1,2}(\Omega)$ in the decomposition \eqref{est-tp5},  we may extend it to the whole space $\R^{3}$ by using the classical extension operator in Sovolev spaces,  still denoted by $\tilde p_{\e}^{(1)} $,  and obtain
$$
\| \tilde p_{\e}^{(1)} \|_{W^{1,2}(\R^{3})} \leq C \|\tilde  p_{\e}^{(1)} \|_{W^{1,2}(\Omega)}  \leq C.
$$
Let $S_\s$ be the standard  Friedrichs's mollification operator and define
$
\tilde Z_{\e} = S_{\de_{3}\e}[\tilde p_{\e}^{(1)} ] .
$ 
Then $\tilde Z_{\e}  \in C^{\infty}(\R^{3})$ and
\ba\label{est-tZe}
& \|\tilde Z_{\e}\|_{W^{1,2}(\R^{3})}  \leq \|\tilde p^{(1)}_{\e}\|_{W^{1,2}(\R^{3})}  \leq C,  \quad \|\tilde  Z_{\e} - \tilde p^{(1)}_{\e} \|_{L^{2}(\R^{3})} \leq C \e, \\
 &  \| \nabla \tilde Z_{\e}\|_{L^{6}(\R^{3})}  \leq  C \e^{-1} \|\tilde p^{(1)}_{\e}\|_{L^{6}(\R^{3})}  \leq C \e^{-1} \|\tilde p^{(1)}_{\e}\|_{W^{1,2}(\R^{3})}   \leq C \e^{-1}. 
\ea
For each $k\in \Z^{3}$, let $Z_{k}$ be the average of $\tilde Z_{\e}$ on $\e Q_{k}$, and let $\chi_{k} \in C_{c}^{\infty}(B(x_{\e, k}, \de_{4} \e))$ satisfy
$$
\chi_{k}  = 1 \  \mbox{on}  \ B(x_{\e, k}, \de_{3} \e)), \quad  0 \leq \chi_{k} \leq 1, \quad |\nabla \chi_{k}| \leq C \e^{-1}.
$$
Define
$$
Z_{\e} = \tilde Z_{\e} + \sum_{k\in \Z^{3}} \chi_{k} (Z_{k} - \tilde Z_{\e}). 
$$
Then $Z_{\e} = Z_{k}$ in $ B(x_{\e, k}, \de_{3} \e))$ for each $k\in \Z^{3}$. Moreover, by the Poincare--Wirtinger inequality on each cell $\e Q_{k}$ and the fact that $\supp \chi_{k} \cap \supp \chi_{k'} = \emptyset$ for any $k\neq k'$,   we have 
\ba\label{est-Zk-Ze-1}
\|\sum_{k\in \Z^{3}} \chi_{k} (Z_{k} - \tilde Z_{\e})\|_{L^{2}(\R^{d})}^{2} &  =  \sum_{k\in \Z^{3}} \| \chi_{k} (Z_{k} - \tilde Z_{\e})\|_{L^{2}(\R^{d})}^{2}\leq \sum_{k\in \Z^{3}} \e^{2}\| \nabla (Z_{k} - \tilde Z_{\e})\|_{L^{2}(\e Q_{k})}^{2}  \\
& = \e^{2} \| \nabla \tilde Z_{\e}\|_{L^{2}(\R^{3})}^{2}  \leq C \e^{2},
\ea 
\ba\label{est-Zk-Ze-2}
\| \nabla \sum_{k\in \Z^{3}} \chi_{k} (Z_{k} - \tilde Z_{\e})\|_{L^{2}(\R^{d})}^{2} &  \leq   \sum_{k\in \Z^{3}} \big(\| \chi_{k} \nabla (Z_{k} - \tilde Z_{\e})\|_{L^{2}(\R^{d})}^{2} + \| (\nabla \chi_{k} )(Z_{k} - \tilde Z_{\e})\|_{L^{2}(\R^{d})}^{2} \big)\\
& \leq C \sum_{k\in \Z^{3}}  \| \nabla (Z_{k} - \tilde Z_{\e})\|_{L^{2}(\e Q_{k})}^{2}  \leq C \| \nabla \tilde Z_{\e}\|_{L^{2}(\R^{3})}^{2}    \leq C,
\ea
and
\ba\label{est-Zk-Ze-3}
\| \nabla \sum_{k\in \Z^{3}} \chi_{k} (Z_{k} - \tilde Z_{\e})\|_{L^{6}(\R^{d})}^{6} &  \leq   \sum_{k\in \Z^{3}} \big(\| \chi_{k} \nabla \tilde Z_{\e}\|_{L^{6}(\R^{d})}^{6} + \| (\nabla \chi_{k} )(Z_{k} - \tilde Z_{\e})\|_{L^{6}(\R^{d})}^{6} \big)\\
& \leq C \sum_{k\in \Z^{3}}  \| \nabla (Z_{k} - \tilde Z_{\e})\|_{L^{6}(\e Q_{k})}^{6}    \leq C \| \nabla \tilde Z_{\e}\|_{L^{6}(\R^{3})}^{6}  \leq  C \e^{-6}.
\ea

Our desired  estimates in \eqref{est-Ze} follows immediately from \eqref{est-tZe}--\eqref{est-Zk-Ze-3}.
\end{proof}

For a fixed $0<\de<1$ independent of $\e$,  introduce
 \begin{equation}\label{multipliers}
 F_\delta(t)=(t_+ + \delta)^{\frac{1}{\gamma}}  \ \mbox{for any $t\in \R$}, \quad  z_{\e, \de} : = F_\delta(Z_\e); \quad
 b_\delta(t): = (t^\gamma+\delta)^{\frac{1}{\gamma}} \ \mbox{for any $t \geq 0$}.
\end{equation}
The following key lemma is similar as in \cite{Lu2026}; some additional estimates are given:
\begin{lemma}\label{est-zde-rho} Fix $\de \in (0,1)$. Then
\ba\label{ze-est}
&\| z_{\e, \de} \|_{W^{1,2}(\Omega)} \leq C \de^{\frac{1}{\gamma}-1}, \quad \| z_{\e, \de} \|_{W^{1,6}(\Omega)} \leq C \de^{\frac{1}{\gamma}-1} \e^{-1}, \quad  \|z_{\e, \de} \|_{L^{6\gamma}(\Omega)} \leq  C,\\
& \nabla z_{\e, \de} = 0 \ \mbox{on} \bigcup_{k \in \Z^{3}} B(x_{\e, k}, \de_{3} \e),
\ea
and there holds the estimates
\ba\label{ze-est1}
 & | z_{\e, \de}  -  b_\delta(\vr_{\e}) |  \leq  \e^{\frac{3- \a}{2\gamma}}z_{\e, \de}^{(1)} + \e^{\frac{3- \a}{\gamma}} z_{\e, \de}^{(2)}  + \e^{\frac{3-\a}{\g}} \e^{\frac{(3-q)\a-3}{q\g}} z_{\e, \de}^{(3)}  , \\
 &  \| z_{\e, \de}^{(1)} \|_{L^{2\g}(\Omega_{\e})} +  \| z_{\e, \de}^{(2)} \|_{L^{\b}(\Omega_{\e})}  + \| z_{\e, \de}^{(3)} \|_{L^{\b \g}(\Omega_{\e})} \leq C, \quad \b = 3\g - 3.
\ea
Therefore $ z_{\e, \de}  \to  b_\delta(\vr)$   strongly in  $L^{\b}(\Omega)$ as $\e \to 0$.
\end{lemma}

\begin{proof}[Proof of Lemma \ref{est-zde-rho}] By the estimates in Lemma  \ref{lem-molli-pressure}, we have
\ba
&\| z_{\e, \de}\|_{L^{6\gamma}(\Omega)}  = \| Z_{\e,+} + \de \|_{L^{6}(\Omega)}^{\frac 1 \gamma} \leq C \| Z_{\e,+} + \de \|_{W^{1, 2}(\Omega)}^{\frac 1 \gamma}  \leq C \| Z_{\e} + \de \|_{W^{1, 2}(\Omega)}^{\frac 1 \gamma}  \leq C,\\
&\| \nabla z_{\e, \de}\|_{L^{2 }(\Omega)}  =\frac{1}{\gamma} \| (Z_{\e,+} + \de)^{\frac{1}{\gamma}-1} \nabla Z_{\e,+}\|_{L^{2}(\Omega)}  \leq C \de^{\frac{1}{\gamma}-1} \| \nabla Z_{\e}\|_{L^{2}(\Omega)} \leq C \de^{\frac{1}{\gamma}-1}, \\
&\| \nabla z_{\e, \de}\|_{L^{6 }(\Omega)}  =\frac{1}{\gamma} \| (Z_{\e,+} + \de)^{\frac{1}{\gamma}-1} \nabla Z_{\e,+}\|_{L^{6}(\Omega)}  \leq C \de^{\frac{1}{\gamma}-1} \| \nabla Z_{\e}\|_{L^{6}(\Omega)} \leq C \de^{\frac{1}{\gamma}-1} \e^{-1}. 
\nn\ea
This gives the  three estimates in $\eqref{ze-est}_{1}$.  Since $Z_{\e}$ is constant on each $B(x_{\e, k}, \de_{3} \e)$, so is $z_{\e, \de} = F_\delta(Z_\e).$ Therefore $\nabla z_{\e, \de} = 0$ on $\bigcup_{k \in \Z^{3}} B(x_{\e, k}, \de_{3} \e)$. 

\medskip

 The proof of \eqref{ze-est1} is modified from the argument in \cite{Lu2026}. Using the inequality 
$$
a^{s} - b^{s} \leq |a-b|^{s},  \ \mbox{for any $a, b\geq 0, 0<s<1$}; \quad |s_{+} - t_{+}| \leq |s-t|,  \ \mbox{for any $s,t \in \R$},
$$ 
together with the fact $\tilde p_{\e} = \vr_{\e}^{\g}$ in $\Omega_{\e}$,  we have in $\Omega_{\e}$:
\ba\label{ze-est-1}
| z_{\e, \de}  -  b_\delta(\vr_{\e}) |  & = | (Z_{\e,+} + \delta)^{\frac{1}{\gamma}}  -  (\vr_{\e}^\gamma+\delta)^{\frac{1}{\gamma}} | \leq   | Z_{\e}  - \vr_{\e}^{\g}   |^{\frac{1}{\gamma}}   = | (Z_{\e}  - \tilde p_{\e}   |^{\frac{1}{\gamma}} \\
&  =  | (Z_{\e}  - \tilde p^{(1)}_\e  - \e^{\frac{3-\a}{2}}  \tilde p^{(2)}_\e  -  \e^{3-\a}  \tilde p^{(3)}_\e - \e^{3-\a} \e^{\frac{(3-q)\a-3}{q}} \tilde p^{(4)}_\e |^{\frac{1}{\gamma}}  \\
 & \leq   | (Z_{\e}  - \tilde p^{(1)}_\e|^{\frac{1}{\gamma}}     + \e^{\frac{3-\a}{2\g}}  |\tilde p^{(2)}_\e|^{\frac{1}{\gamma}}     +  \e^{\frac{3-\a}{\g}}  |\tilde p^{(3)}_\e|^{\frac{1}{\gamma}}    + \e^{\frac{3-\a}{\g}} \e^{\frac{(3-q)\a-3}{q\g}} |\tilde p^{(4)}_\e |^{\frac{1}{\gamma}} .
\ea
Then the decomposition estimates in  \eqref{ze-est1} follow from \eqref{ze-est-1}, \eqref{est-Ze}, \eqref{est-tp5}--\eqref{est-tp6}, the Sobolev embedding $W^{1,q'}(\Omega) \hookrightarrow L^{\tilde q}(\Omega)$ and the fact 
$$
q = \frac{\b}{\th} = \frac{3\g - 3}{2\g - 3} \in (2,3], \quad \frac{1}{q'} = 1 -\frac{1}{q} = \frac{\g}{\b} , \quad \frac{1}{\tilde q} =  \frac{1}{q'} - \frac 13 = \frac{1}{3\g - 3} = \frac{1}{\b}.
$$
Together withe the strong convergence of density in \eqref{conv-r-f}, we have  $ z_{\e, \de}  \to  b_\delta(\vr)$   strongly in  $L^{\b}(\Omega)$. 

\end{proof}

\section{Limit passage}

Let $\phi \in C_{c}^{\infty}(\Omega_{\e})$. Since $w^i_{\e}$ vanishes on the holes in $\O_\e$,  we could use $\phi w^i_{\e} z_{\e, \de}$ as a test function in the weak formulation \eqref{wk-eq2} to  obtain
\ba\label{test-phi-w-vr}
\int_\O \vr_\e \vu_\e \otimes \vu_\e : \nabla ( \phi w^i_{\e} z_{\e,\de} ) + p(\vr_\e) \dive ( \phi w^i_{\e} z_{\e,\de} ) \,\dx  = \int_\O \SSS (\nabla \vu_\e) : \nabla ( \phi w^i_{\e} z_{\e,\de} )   - \vr_\e \vf \cdot ( \phi w^i_{\e} z_{\e,\s} ) \,\dx.
\ea
We now analyze the above equality term by term and finally derive the compressible Darcy's law by firstly passing $\e \to 0$  and  then passing $\de\to 0$. 
 Recall the range $\g \in [2,3)$ and $\a \in (1, \frac 32)$. We will frequently use the estimates for $z_{\e, \de}$ in Lemma \ref{est-zde-rho}  and the estimates for $(w_\e^{i},q_{\e}^{i})$ in Proposition \ref{lem-local-1}.

\subsection{The convective  term}

The first term on the left hand side of \eqref{test-phi-w-vr} can be written as
\ba\label{test-phi-w-vr-10}
I_1&:=\int_\O \vr_\e \vu_\e \otimes \vu_\e : \nabla ( \phi w^i_{\e} z_{\e,\de} ) \,\dx  =  \int_\O \vr_\e \vu_\e \otimes \vu_\e : (\nabla  \phi)\otimes w^i_{\e} z_{\e,\de}  \,\dx  \\
&\quad + \int_\O \vr_\e \vu_\e \otimes \vu_\e : \phi \nabla w^i_{ \e} z_{\e,\de}  \,\dx + \int_\O \vr_\e \vu_\e \otimes \vu_\e : \phi w^i_{\e}\otimes \nabla z_{\e,\de} \,\dx.
\ea
By the estimates for $(\vr_\e, \vu_\e)$ in \eqref{est-r-2} and \eqref{est-u-3}, the estimates for $w^i_{\e}$ in Proposition \ref{lem-local-1},  and the estimates for $z_{\e,\de}$ in Lemma \ref{est-zde-rho}, we have
\ba\label{test-phi-w-vr-11}
 \int_\O \vr_\e \vu_\e \otimes \vu_\e : (\nabla  \phi)\otimes w^i_{\e} z_{\e,\de}  \,\dx &\leq \|\vr_\e\|_{L^{\b }(\O)} \|\vu_\e\|_{L^6(\O)}^2 \|\nabla  \phi\|_{L^\infty(\O)}  \|w^i_{\e}\|_{L^\infty(\O)}  \|z_{\e,\de}\|_{L^{6\g}(\O)}\\
 &\leq C \e^{3-\a}, 
 \nn\ea
\ba\label{test-phi-w-vr-12}
\int_\O \vr_\e \vu_\e \otimes \vu_\e : \phi \nabla w^i_{\e} z_{\e,\de}  \,\dx &\leq \|\vr_\e\|_{L^{\b}(\O)} \|\vu_\e\|_{L^6(\O)}^2 \|\phi\|_{L^\infty(\O)}  \|\nabla w^i_{\e}\|_{L^{(1-\frac{1}{\b} - \frac{1}{3} - \frac{1}{6\g})^{-1}}(\O)}  \|z_{\e,\de}\|_{L^{6\gamma}(\O)}\\
 &\leq C \e^{3-\a} \|\nabla w^i_{\e}\|_{L^{4}(\O)}  \leq C \e^{3-2\a} \e^{\frac{3}{4}(\a -1)},
\nn\ea
and
\ba\label{test-phi-w-vr-13}
\int_\O \vr_\e \vu_\e \otimes \vu_\e : \phi w^i_{\e}\otimes \nabla z_{\e,\de} \,\dx & \leq \|\vr_\e\|_{L^{\b}(\O)} \|\vu_\e\|_{L^6(\O)}^2 \|\phi\|_{L^\infty(\O)}  \|w^i_{\e}\|_{L^\infty(\O)}  \|\nabla z_{\e,\de}\|_{L^{3}(\O)}\\
 &\leq C \e^{3-\a} \e^{-\frac 12} \de^{\frac{1}{\g} - 1}.
\nn\ea
We thus have $I_1 \to 0 $ as $\e \to 0$.  

\subsection{The pressure term}

For the second term on the left hand side of \eqref{test-phi-w-vr}, due to $\dive w^i_{\e=0}$, we have
\ba\label{test-phi-w-vr-20}
I_{2}&:=\int_\O  p(\vr_\e) \dive ( \phi w^i_{\e} z_{\e,\de} ) \,\dx  = \int_\O  \tilde p_\e ( \nabla \phi \cdot  w^i_{\e} z_{\e,\de} +  \phi  w^i_{\e}  \cdot \nabla z_{\e,\de}) \,\dx\\
& = \int_\O  Z_{\e} ( \nabla \phi \cdot  w^i_{\e} z_{\e,\de} +  \phi  w^i_{\e}  \cdot \nabla z_{\e,\de}) \,\dx + \int_\O  (\tilde p_\e - Z_{\e}) ( \nabla \phi \cdot  w^i_{\e} z_{\e,\de} +  \phi  w^i_{\e}  \cdot \nabla z_{\e,\de}) \,\dx \\
&= : I_{2,1} + I_{2,2}.
\ea
To handle $ I_{2,1}$, we introduce
$$
 G_\delta(t): =\int_0^t F_\delta(\tau)\, {\rm d} \tau,\quad H_\delta(t): = t F_\delta(t)-G_\delta(t).
$$
Then $\nabla H_\delta(Z_\varepsilon)=Z_\varepsilon\nabla z_{\e, \de}$, and
\ba\label{test-phi-w-vr-21}
I_{2,1} &= \int_\O  ( Z_{\e} F_{\de}(Z_{\e}) \nabla \phi \cdot  w^i_{\e}  + \phi  w^i_{\e}  \cdot \nabla H_{\de}(Z_{\e})\,\dx \\
&  =   \int_\O  ( Z_{\e} F_{\de}(Z_{\e}) \nabla \phi \cdot  w^i_{\e}   -  H_{\de}(Z_{\e}) \nabla \phi \cdot  w^i_{\e}   \,\dx  \\
& =  \int_\O   G_{\de}(Z_{\e}) \nabla \phi \cdot  w^i_{\e}     \,\dx.
\ea
Direct computation gives
\ba
 G_\delta(t) &=\int_0^t (\tau + \de)^{\frac 1 \gamma}\, {\rm d} \tau =  \frac{\g}{\g+1} \big ( (t+\de)^{\frac{\g+1}{\g}}  - \de^{\frac{\g+1}{\g}}   \big) , \quad \mbox{for} \ t\geq 0;\\
  G_\delta(t) & =\int_0^t \de ^{\frac 1 \gamma}\, {\rm d} \tau =   t \de ^{\frac 1 \gamma},  \quad \mbox{for} \ t \leq 0.
 \nn\ea
Thus, 
\ba\label{test-phi-w-vr-23}
I_{2,1}  & =  \int_\O    \frac{\g}{\g+1} \big ( (Z_{\e,+}+\de)^{\frac{\g+1}{\g}}  - \de^{\frac{\g+1}{\g}}   \big) \nabla \phi \cdot  w^i_{\e}     \,\dx +  \int_\O  Z_{\e,-} \de^{\frac 1 \g}  \nabla \phi \cdot  w^i_{\e}     \,\dx \\
& = \int_\O    \frac{\g}{\g+1} \big ( (Z_{\e,+}+\de)^{\frac{\g+1}{\g}}  - \de^{\frac{\g+1}{\g}}   \big) \nabla \phi \cdot  w^i_{\e}     \,\dx + O(\de^{\frac 1 \g}).
\ea
By \eqref{lem-molli-pressure},  and \eqref{est-tp5}--\eqref{est-tp6}, we have the strong convergence $Z_{\e} \to \tilde p = \vr^{\gamma}$ in $L^{\frac{\b}{\g}}(\Omega)$. Due to the inequality $|a^{s} -b^{s}| \leq s  |a-b| (|a|+|b|)^{s-1} $ for any $s\geq 1,  \ a, b \in \R_{+}$, we have
$$
(Z_{\e,+}+\de)^{\frac{\g+1}{\g}} \to (\vr^{\g}+\de)^{\frac{\g+1}{\g}}  \ \mbox{strongly in} \ L^{\frac{\b}{\g+1}}(\Omega).
$$
 Here we shall need $\gamma\geq 2$ to ensure $\b \geq \g +1$. Together with the fact $w^{i}_{\e} \to e^{i}$ strongly in $L^{q}(\Omega)$ for any $q\in [1, \infty)$ (see \eqref{estW-I}), we thus have
\ba\label{limt-I2-1}
I_{2,1} \to \int_\O   G_{\de}(\vr^{\gamma}) \nabla \phi \cdot  e^i     \,\dx + O(\de^{\frac 1 \g}), \quad \mbox{as $\e \to 0$}.
\ea

For $I_{2,2}$, by \eqref{est-tp5}--\eqref{est-tp6}, \eqref{est-Ze} and \eqref{ze-est}-\eqref{ze-est1}, we have
\ba\label{test-phi-w-vr-22}
 I_{2,2} & =  \int_\O  (\tilde p_\e^{(1)} - Z_{\e}) ( \nabla \phi \cdot  w^i_{\e} z_{\e,\de} +  \phi  w^i_{\e}  \cdot \nabla z_{\e,\de}) \,\dx \\
 & \quad +  \int_\O  ( \e^{\frac{3-\a}{2}}  \tilde p^{(2)}_\e + \e^{3-\a}  \tilde p^{(3)}_\e + \e^{3-\a} \e^{\frac{(3-q)\a-3}{q}} \tilde p^{(4)}_\e) ( \nabla \phi \cdot  w^i_{\e} z_{\e,\de} +  \phi  w^i_{\e}  \cdot \nabla z_{\e,\de}) \,\dx   \\
 &  \leq C (\|\tilde p_\e^{(1)} - Z_{\e}\|_{L^2(\O)}  + \e^{\frac{3-\a}{2}}  \|\tilde p_\e^{(2)} \|_{L^2(\O)}  )\|w^i_{\e}\|_{L^\infty(\O)}    \| z_{\e,\de}\|_{W^{1,2}(\O)}    \\
 & \quad +  C\e^{3-\a} \| \tilde p^{(3)}_\e\|_{L^{q'}(\Omega_{\e})}\|w^i_{\e}\|_{L^\infty(\O)}    \| z_{\e,\de}\|_{W^{1,q}(\O)}  \\
 & \quad + C \e^{3-\a} \e^{\frac{(3-q)\a-3}{q}}  \| \tilde p^{(4)}_\e\|_{L^{\b}(\Omega_{\e})}\|w^i_{\e}\|_{L^\infty(\O)}    \| z_{\e,\de}\|_{W^{1,2}(\O)} \\
& \leq  C (\e^{\frac{3-\a}{2}}  +\e^{3-\a} \e^{-\frac 12} + \e^{3-2\a} \e^{\frac{3(\a - 1)}{q}} ) \de^{\frac{1}{\gamma} - 1} \to 0,  \ \mbox{as $\e \to 0$}.
\ea

Consequently, 
\ba\label{limt-I2}
I_{2} \to \int_\O   G_{\de}(\vr^{\gamma}) \nabla \phi \cdot  e^i     \,\dx + O(\de^{\frac 1 \g}), \quad \mbox{as $\e \to 0$}.
\ea

\subsection{The stress tensor term}

We now deal with the term related to the stress tensor:
\ba\label{test-phi-w-vr-3}
I_{3} & : =  \int_\O \SSS(\nabla \vu_\e) : \nabla ( \phi w^i_{\e} z_{\e,\de} )\,\dx  \\
& = \int_\O \mu \nabla \vu_\e : \nabla ( \phi w^i_{\e} z_{\e,\de} )\,\dx  + \int_\O (\l + \frac{\mu}{3}) \dive \vu_\e \dive( \phi w^i_{\e} z_{\e,\de} )\,\dx =: I_{3,1} + I_{3,2}.
\ea

Using $\dive w_{\e}^{i} = 0$ gives
\ba\label{test-phi-w-vr-30}
I_{3,2} &  = \int_\O (\l + \frac{\mu}{3}) \dive \vu_\e (w^i_{\e} z_{\e,\de} \cdot \nabla \phi    +  \phi  w^i_{\e} \cdot \nabla z_{\e,\de} )\,\dx \\
& \leq \|\dive \vu_\e\|_{L^{2}(\Omega)} \left(  \|z_{\e,\de}\|_{L^{6\g}(\O)} \|w^i_{\e}\|_{L^\infty(\O)}  +   \| \nabla z_{\e,\de}\|_{L^{2}(\O)} \|w^i_{\e}\|_{L^\infty(\O)}  \right) \leq  C \e^{\frac{3-\a}{2}}  \de^{\frac{1}{\gamma} - 1} \to 0, 
\ea
 as $\e \to 0$.
 
 \medskip

For $I_{3,1}$, we compute 
\ba\label{test-phi-w-vr-31}
I_{3,1} & = \int_\O \mu \nabla \vu_\e :  \left( \phi  z_{\e,\de} \nabla w^i_{\e} + \nabla (\phi z_{\e,\de}) \otimes w^i_{\e}  \right) \,\dx \\
& =  \int_\O \mu \nabla ( \phi z_{\e,\de} \vu_\e) :  \nabla w^i_{\e}  \,\dx  -  \int_\O \mu  \nabla (\phi z_{\e,\de} ) \otimes \vu_\e :  \nabla w^i_{\e}  \,\dx + \int_\O \mu \nabla \vu_\e :  ( \nabla (\phi z_{\e,\de}) \otimes w^i_{\e}) \,\dx.
\ea
Using the  estimate of $z_{\e,\de}$ in Lemma \ref{est-zde-rho}  and the estimate of $w_{\e}^{i}$ in Proposition \ref{lem-local-1} gives the following estimate for the last term in \eqref{test-phi-w-vr-31}:
\ba\label{test-phi-w-vr-32-1}
   \int_\O \mu \nabla \vu_\e :  ( \nabla (\phi z_{\e,\de}) \otimes w^i_{\e}) \,\dx  & \leq C   \|\nabla \vu_\e \|_{L^2(\O)} \|w^i_{\e}\|_{L^\infty(\O)}  \| z_{\e,\de}\|_{W^{1,2}(\O)}  \\
&  \leq C  \e^{\frac{3-\a}{2}}    \de^{\frac{1}{\gamma} - 1}   \to 0,  \quad \mbox{as $\e \to 0$}.
\ea

For the second term on the right hand side of \eqref{test-phi-w-vr-31}, we use the fact  $z_{\e,\de}$ is constant on each $\e Q_{k} \setminus B(x_{\e,k}, \de_{3} \e)$ and the decay estimates of $w_{\e}^{i}$ away from the holes in Proposition \ref{lem-local-1} to deduce
\ba\label{test-phi-w-vr-32-2}
& -  \int_\O \mu  \nabla (\phi z_{\e,\de} ) \otimes \vu_\e :  \nabla w^i_{\e}  \,\dx  \\
& \quad \leq C  \| \vu_\e \|_{L^2(\O)}  \big( \|\nabla w^i_{\e}\|_{L^\infty( \cup_{k\in K_{\e}} (\e Q_{k} \setminus B(x_{\e,k}, \de_{3} \e)))}  \| \nabla z_{\e,\de}\|_{L^{2}(\O)}  +  \| \nabla w^i_{\e}\|_{L^{\frac{6\g}{3\g-1}}(\O)}  \|z_{\e,\de}\|_{L^{6\gamma}(\O)} \big) \\
& \quad \leq C  (\e^{3 - \a}  \e^{\a - 2}  \de^{\frac{1}{\gamma} - 1} + \e^{3 - 2\a}  \e^{\frac{3(3\g-1)(\a-1)}{6\g}}  )  \to 0,  \quad \mbox{as $\e \to 0$}.
\ea

For the first term on the right hand side of \eqref{test-phi-w-vr-31},  by \eqref{We-Qe-eq},  we have 
 \ba\label{test-phi-w-vr-33}
& \int_\O \mu \nabla ( \phi z_{\e,\de} \vu_\e) :  \nabla w^i_{\e}  \,\dx  =  \mu \langle -\Delta w_\e^{i} ,  \phi z_{\e,\de} \vu_\e \rangle_{\O_{\e}} \\
&=   \mu \langle (-\Delta w_\e^{i} + \nabla q_\e^{i} - \e^{\a - 3} M_{0}^{i},  \phi z_{\e,\de} \vu_\e \rangle_{\O_{\e}}   - \mu \langle \nabla q_\e^{i},  \phi z_{\e,\de} \vu_\e \rangle_{\O_{\e}}  + \mu \e^{\a - 3} \langle   M_{0}^{i},  \phi z_{\e,\de} \vu_\e \rangle_{\O_{\e}} ,
\ea
where
 \ba\label{test-phi-w-vr-34}
& \mu \langle (-\Delta w_\e^{i} + \nabla q_\e^{i} - \e^{\a - 3} M_{0}^{i},  \phi z_{\e,\de} \vu_\e \rangle_{\O_{\e}}  \leq C \e  \e^{\a - 3} \|\phi z_{\e,\de} \vu_\e\|_{W^{1,2}_{0}(\Omega_{\e})} \leq C \de^{\frac{1}{\gamma} - 1} \e^{\frac{\a - 1}{2}} \to 0,
\ea
 as $\e \to 0$. Using the strong convergence $ z_{\e, \de}  \to  b_\delta(\vr) $    in  $L^{\b}(\Omega)$ and the weak convergence $\e^{\a- 3} \vu_{\e} \to \vu$   in $L^{2}(\Omega)$ gives
\ba\label{test-phi-w-vr-35}
 \mu \e^{\a - 3} \langle   M_{0}^{i},  \phi z_{\e,\de} \vu_\e \rangle_{\O_{\e}} \to \mu \int_{\Omega}  M_{0}^{i} \phi b_\delta(\vr)  \vu\, \dx.
 \ea

 Now it is left to handle the term $- \mu \langle \nabla q_\e^{i},  \phi z_{\e,\de} \vu_\e \rangle_{\O_{\e}}$.  Using the renormalized continuity  equation  gives
 \ba\label{test-phi-w-vr-36}
 & - \mu \langle \nabla q_\e^{i},  \phi z_{\e,\de} \vu_\e \rangle_{\O_{\e}} \\
 &=  - \mu \langle \nabla (q_\e^{i} \phi),  z_{\e,\de} \vu_\e \rangle_{\O_{\e}} + \mu \langle q_\e^{i}, \nabla \phi \cdot  z_{\e,\de} \vu_\e \rangle_{\O_{\e}} \\
 & = - \mu \langle \nabla (q_\e^{i} \phi),  b_{\de} (\vr_{\e}) \vu_\e \rangle_{\O_{\e}} - \mu \langle \nabla (q_\e^{i} \phi),  (z_{\e, \de} - b_{\de} (\vr_{\e}) )\vu_\e \rangle_{\O_{\e}} + \mu \langle q_\e^{i}, \nabla \phi \cdot  z_{\e,\de} \vu_\e \rangle_{\O_{\e}}\\
&=  \mu \langle  q_\e^{i} \phi,  ( b_{\de}( \vr_{\e}) - b_{\de}'(\vr_{\e}) \vr_{\e} ) \dive \vu_{\e} \rangle_{\O_{\e}} - \mu \langle \nabla (q_\e^{i} \phi),  (z_{\e, \de} - b_{\de} (\vr_{\e}) )\vu_\e \rangle_{\O_{\e}} + \mu \langle q_\e^{i}, \nabla \phi \cdot  z_{\e,\de} \vu_\e \rangle_{\O_{\e}} \\
&=  \mu \langle  q_\e^{i} \phi,  ( b_{\de}( \vr_{\e}) - b_{\de}'(\vr_{\e}) \vr_{\e} ) \dive \vu_{\e} \rangle_{\O_{\e}} + \mu \langle q_\e^{i} , \nabla\phi \cdot   b_{\de} (\vr_{\e}) \vu_\e \rangle_{\O_{\e}}  - \mu \langle \nabla q_\e^{i} , \phi  (z_{\e, \de} - b_{\de} (\vr_{\e}) )\vu_\e \rangle_{\O_{\e}}.
 \ea
The first term on the right hand side of \eqref{test-phi-w-vr-36} is uniformly small as $\de \to 0$: 
 \ba\label{test-phi-w-vr-37}
   | \langle  q_\e^{i} \phi,  ( b_{\de}( \vr_{\e}) - b_{\de}'(\vr_{\e}) \vr_{\e} ) \dive \vu_{\e} \rangle_{\O_{\e}} |  &  =    | \langle  q_\e^{i} \phi,  \de (\vr_{\e}^{\gamma} + \de)^{\frac{1}{\g}-1}  \dive \vu_{\e} \rangle_{\O_{\e}} | \\
   &\leq \de^{\frac 1 \gamma}    \|q_\e^{i}\|_{L^{2}(\Omega)} \| \phi\|_{L^{\infty}(\Omega)}  \|\dive\vu_{\e}\|_{L^{2}(\Omega)}  \\
   & \leq C \de^{\frac 1 \gamma}  \e^{\frac{\a - 3}{2}} \e^{\frac{3-\a}{2}} \leq C \de^{\frac 1 \gamma} .
 \ea

 The second term and the third term on the right hand side of \eqref{test-phi-w-vr-36} are more difficult to estimate,  particularly for the endpoint case $\g = 2$.  If $\g = 2$, then $\b = 3$ and the second term on the right hand side of \eqref{test-phi-w-vr-36} does not have any smallness by direct estimate:
 \ba\label{test-phi-w-vr-38}
 \langle q_\e^{i} , \nabla\phi \cdot   b_{\de} (\vr_{\e})  \vu_\e \rangle_{\O_{\e}} & \leq  \|q_\e^{i}\|_{L^{2}(\Omega)} \| \nabla \phi\|_{L^{\infty}(\Omega)} \| b_{\de} (\vr_{\e}) \|_{L^{3}(\Omega)}  \|\vu_{\e}\|_{L^{6}(\Omega)} \\
 &\leq C \e^{\frac{\a-3}{2}}   \e^{\frac{3-\a}{2}} \leq C.
 \ea
For the third term on the right hand side of \eqref{test-phi-w-vr-36}, direct computation gives no smallness either: 
 \ba\label{test-phi-w-vr-39}
 \langle \nabla q_\e^{i} , \phi  (z_{\e, \de} - b_{\de} (\vr_{\e}) )\vu_\e \rangle_{\O_{\e}} &\leq  \| \nabla q_\e^{i}\|_{L^{2}(\Omega)} \|  \phi\|_{L^{\infty}(\Omega)} \| z_{\e, \de} - b_{\de} (\vr_{\e} \|_{L^{2\g}(\Omega)}  \|\vu_{\e}\|_{L^{\frac{2\g}{\g-1}}(\Omega)}  \\
 &\leq C \e^{ -2\a + \frac{3(\a-1)}{2}} \e^{\frac{3-\a}{ 2\g}} \e^{(1-\frac{3}{4\g})(3-\a)} = C \e^{-\frac{3( \a - 1)}{2} - \frac{3-\a}{4\g} },
 \ea
where the power $-\frac{3( \a - 1)}{2} - \frac{3-\a}{4\g}$ is always negative for any $\g\geq 1, \  1\leq \a\leq 3$. A key observation is that the velocity field is zero on the holes and the local problem decays fast away from the holes. The following lemma, which follows exactly from the argument  in \cite{Lu2026}, is crucial: 
\begin{lemma}\label{lem-qru}
Let $r\geq 2$. For each $\vv \in W^{1,2}_0(\Omega_\varepsilon;\R^3)$,
\be\label{qu-est}
\| \vv  q_\e ^i\|_{L^{r'}(\Omega_{\e})}  \leq C \e^{(\frac{3}{2}-\frac{3}{r}) \a }\varepsilon^{-\frac{3}{2} + \frac{3}{r}} \|\nabla \vv \|_{L^{2}(\Omega_{\e})}, \quad \| \vv \cdot\nabla q_\e ^i\|_{L^{r'}(\Omega_{\e})}  \leq C \e^{(\frac{1}{2}-\frac{3}{r}) \a }\varepsilon^{-\frac{3}{2} + \frac{3}{r}}  \|\nabla \vv \|_{L^{2}(\Omega_{\e})}.
\nn\ee

\end{lemma}

Applying  Lemma \ref{lem-qru} gives 
 \ba\label{test-phi-w-vr-310}
 \langle q_\e^{i} , \nabla\phi \cdot   b_{\de} (\vr_{\e})  \vu_\e \rangle_{\O_{\e}} & \leq   \| \nabla \phi\|_{L^{\infty}(\Omega)} \| b_{\de} (\vr_{\e}) \|_{L^{3}(\Omega)}  \|\vu_{\e} q_{\e}^{i}\|_{L^{\frac{3}{2}}(\Omega)} \\
 &\leq C \e^{\frac{\a}{2} }\varepsilon^{-\frac{1}{2}}   \|\nabla \vu_{\e}\|_{L^{2}(\Omega)} \leq C \e^{\frac{\a-1}{2} } \e^{\frac{3-\a}{2}} = C \e.
 \ea

We further use the estimates in \eqref{ze-est1} to deduce 
  \ba\label{test-phi-w-vr-311}
 &\langle \nabla q_\e^{i} , \phi  (z_{\e, \de} - b_{\de} (\vr_{\e}) )\vu_\e \rangle_{\O_{\e}} \\
 & \leq   C  \|  \phi\|_{L^{\infty}(\Omega)}  \big( \e^{\frac{3-\a}{2\g}}\| \vu_{\e}\cdot\nabla q_\varepsilon^i\|_{L^{(2\g)'}(\Omega_{\e})}  +\e^{\frac{3-\a}{\g}} \| \vu_{\e}\cdot\nabla q_\varepsilon^i\|_{L^{\b'}(\Omega_{\e})}   + \e^{\frac{3-\a}{\g}} \e^{\frac{(3-q)\a-3}{q\g}} \| \vu_{\e}\cdot\nabla q_\varepsilon^i\|_{L^{(\b\g)'}(\Omega_{\e})}   \big).
 \nn\ea
 Again  applying Lemma \ref{lem-qru} gives
  \ba\label{test-phi-w-vr-312}
& \e^{\frac{3-\a}{2\g}}\| \vu_{\e}\cdot\nabla q_\varepsilon^i\|_{L^{(2\g)'}(\Omega_{\e})}  \leq   C \e^{\frac{3-\a}{2\g}} \e^{\frac{3-\a}{2}} \e^{(\frac{1}{2}-\frac{3}{2\gamma}) \a }\varepsilon^{-\frac{3}{2} + \frac{3}{2\gamma}}  = C \e^{\frac{3-2\a}{\g}},\\
& \e^{\frac{3-\a}{\g}} \| \vu_{\e}\cdot\nabla q_\varepsilon^i\|_{L^{\b'}(\Omega_{\e})} \leq C \e^{\frac{3-\a}{\g}} \e^{\frac{3-\a}{2}} \e^{(\frac{1}{2}-\frac{3}{\b}) \a }\varepsilon^{-\frac{3}{2} + \frac{3}{\b}}  = C \e^{\frac{(\g  - 3 + \a) + \g(3- 2\a)}{\g(\g - 1)}},\\
&\e^{\frac{3-\a}{\g}} \e^{\frac{(3-q)\a-3}{q\g}} \| \vu_{\e}\cdot\nabla q_\varepsilon^i\|_{L^{(\b\g)'}(\Omega_{\e})}    \leq C \e^{\frac{3-2\a}{\g}} \e^{\frac{3(\a-1)}{q\g}} \e^{\frac{3-\a}{2}} \e^{(\frac{1}{2}-\frac{3}{\b \g}) \a }\varepsilon^{-\frac{3}{2} + \frac{3}{\b\g}}  = C \e^{\frac{\g + \a \g +1 - 3 \a}{\g(\g-1)}},
 \nn\ea 
where the powers of $\e$ are all positive due to the constrain  $  1<\a<\frac{3}{2}$ and  $ \g  \geq 2$. Therefore, 
\ba\label{test-phi-w-vr-313}
I_{3} \to  \mu \int_{\Omega}  M_{0}^{i} \phi b_\delta(\vr)  \vu\, \dx + O(\de^{\frac 1 \g}), \ \mbox{as $\e \to 0$.}
\ea

\subsection{End of the proof}
For the last term in \eqref{test-phi-w-vr} related to the external force,  due to the strong convergence $z_{\e,\s} \to b_{\de}(\vr) $ in $L^{\b}(\Omega_{\e})$,  there holds
\ba\label{end-1}
\int_\O   \vr_\e \vf \cdot ( \phi w^i_{\e} z_{\e,\s} ) \,\dx \to \int_\O   \vr  \vf \cdot ( \phi e^{i} b_{\de}(\vr) ) \,\dx .
\ea
Summarizing the above estimates for $I_{1}, I_{2}, I_{3}$ and passing $\e \to 0$ in \eqref{test-phi-w-vr} implies
\ba\label{end-2}
 \int_\O   G_{\de}(\vr^{\gamma}) \nabla \phi \cdot  e^i     \,\dx = \mu \int_{\Omega}  M_{0}^{i} \phi b_\delta(\vr)  \vu\, \dx  - \int_\O   \vr  \vf \cdot ( \phi e^{i} b_{\de}(\vr) ) \,\dx + O(\de^{\frac{1}{\gamma}}).
\ea
Since $ \vr\in L^{\b} (\Omega)$,  using the inequality  $0\le b_\delta(t)-t \leq \delta^{\frac{1}{\gamma}}$ for any $t\geq 0$,  implies
$$
 b_\delta(\vr) \to \vr \quad \mbox{strongly in}  \ L^{\b}(\Omega), \quad \mbox{as $\de\to 0$.}
$$
Similarly, we have as $\de\to 0$, 
$$
 G_\delta(\vr^{\g}) = \int_0^{\vr^{\g}}(t+\delta)^{\frac{1}{\gamma}} \,{\rm d}  t = \frac{\gamma}{\gamma+1} ((\vr^{\g}+\delta)^{1+\frac{1}{\gamma}} - \delta^{1+\frac{1}{\gamma}})
 \to\frac{\gamma}{\gamma+1} \vr^{\g+1}\quad \mbox{strongly in } L^\frac{\b}{\g+1}(\Omega).
$$

Hence, passing $\de \to 0$ in \eqref{end-2} implies
\ba\label{end-3}
 \frac{\g}{\g+1} \int_\O   \vr^{\gamma+1} \nabla \phi \cdot  e^i     \,\dx = \mu \int_{\Omega}  M_{0}^{i} \phi \vr   \vu\, \dx  - \int_\O   \vr  \vf \cdot ( \phi e^{i} \vr) \,\dx,
\ea
which gives, in the sense of distribution,
\ba\label{end-4}
 \mu   M_{0}  \vr \vu =  \vr^2 \vf - \frac{\g}{\g+1} \nabla  \vr^{\g+1}  \ \mbox{in $\Omega$}.
\ea
Recall the fact $\vr^\g \in W^{1,2}(\O)$. Then we finally obtain
\ba\label{end}
 \mu   M_{0} \vu =   \vr \vf - \nabla  \vr^{\g}  \ \mbox{in $\{\vr>0\}$}.
\ea
It follows form $\dive(\vr_{\e} \vu_{\e})$ that $\dive(\vr \vu) = 0$.

\section*{Acknowledgements}
The author is partially supported by Basic Research Program of Jiangsu (Grant No. BK20240058), by National Natural Science Foundation of China (Grant No. 12671257), and  by the Fundamental Research Funds for the Central Universities (Grant No. 2026300394).

%
\section*{Conflict of interest }
No.

\section*{AI disclosure} No AI tools were used in developing and completing this work.


\end{document}